\documentclass[11pt]{article}

\usepackage{amsmath, amsthm, amssymb}
\usepackage[misc]{ifsym}
\usepackage{mathtools, algorithm, algpseudocode, paralist}
\usepackage{epsfig}
\usepackage{epstopdf} 
\usepackage{geometry} 
\usepackage{graphicx, color, xcolor, booktabs}
\usepackage{subcaption}
\usepackage{fancyhdr}  
\usepackage{footmisc}
\usepackage{nicefrac}
\usepackage{titlesec}
\usepackage{bbding,pifont}
\usepackage{enumerate}
\numberwithin{equation}{section}   
\usepackage[scheme=plain]{ctex} 
\usepackage{latexsym}

\newtheorem{theorem}{Theorem}[section]
\newtheorem{lemma}{Lemma}[section]

\newtheorem{prop}{Proposition}[section]

\theoremstyle{definition}

\newtheorem{remark}{Remark}[section]

\newcommand{\abs}[1]{\lvert#1\rvert}

\usepackage[bookmarksnumbered, colorlinks, plainpages]{hyperref}
\hypersetup{urlcolor=blue, citecolor=red}

\title{\Large Global-in-time energy stability analysis for a second-order accurate exponential time differencing Runge--Kutta scheme for the epitaxial growth model with slope selection}  

\author{
	Yuanyi Sheng\thanks{School of Mathematical Sciences, Beijing Normal University, Beijing 100875, China (yuanyisheng@mail.bnu.edu.cn)}
	\and
	Xiao Li\thanks{Corresponding author.
Key Laboratory of Mathematics and Complex Systems (Ministry of Education),
School of Mathematical Sciences, Beijing Normal University, Beijing 100875, China (lixiao@bnu.edu.cn)}
}    
\date{ }

\begin{document}
	\maketitle
	\begin{abstract}
In this work, we present the global-in-time energy stability analysis for a second-order stabilized exponential time differencing Runge--Kutta scheme applied to the epitaxial growth model with slope selection. The primary theoretical difficulties stem from the lack of Lipschitz nature of the nonlinear gradient potential and the exponential growth inherent in standard Gronwall-type estimates over extended time intervals. To address these challenges, we develop an analytical framework that eliminates the assumption of any artificial gradient bound. By employing an inductive methodology combined with weighted Sobolev estimates, we establish a uniform-in-time discrete $H^3$ bound for the numerical solution. This bound is then absorbed into a logarithmic factor by a log-interpolation-embedding inequality, which in turn provides a uniform-in-time discrete $L^\infty$ bound of the numerical gradient and an explicit characterization of the stabilization parameter. Under a mild time-step constraint, we prove that the proposed scheme preserves the original energy dissipation law. Extensive long-time numerical simulations are conducted to verify the spatial-temporal accuracy and the physical power-law scaling dynamics.

		\bigskip
		
		\bigskip
		
	\end{abstract}

\section{Introduction}

Molecular beam epitaxy is a fundamental technique for fabricating high-quality thin films and semiconductor nanostructures,
with broad applications in modern electronics, optoelectronics, and nanotechnology \cite{brune2014epitaxial,stroscio1993homoepitaxial,villain1991continuum}.
Consider the two-dimensional epitaxial thin film growth model,
governed by the partial differential equation
\begin{equation}\label{ss gradient}
	\frac{\partial h}{\partial t}=\nabla\cdot[(\abs{\nabla h}^2-1)\nabla h]-\delta\Delta^2 h,
\end{equation}
where $h=h(\mathbf{x},t)$ denotes the scaled height of the film surface relative to a flat reference plane,
defined over the spatial domain $\Omega=(0,L)^2$,
and $\delta>0$ is a constant related to the surface tension.
The evolution equation \eqref{ss gradient} can be interpreted as the $L^2$ gradient flow of the free energy functional
\begin{equation}\label{ss energy}
	E(h)=\int_{\Omega}\Big[\frac{\delta}{2}\abs{\Delta h}^2+\frac{1}{4}(\abs{\nabla h}^2-1)^2\Big]\,\mathrm{d}\mathbf{x}.
\end{equation}
In \eqref{ss energy}, the fourth-order term models surface diffusion, whereas the nonlinear second-order term accounts for the Ehrlich--Schwoebel barrier effect.
This kinetic asymmetry arises because adatoms must surmount a higher energy barrier to attach to a step edge from an upper terrace than from a lower one,
thereby inducing an uphill atom flux and drives the formation of pyramidal mounds \cite{ehrlich1966atomic,li2003thin,schwoebel1969step,schwoebel1966step}.
From a mathematical perspective, this physical mechanism is characterized by the nonlinear bulk potential,
which gives the energetic preference for epitaxial films whose slopes satisfy $|\nabla h| = 1$. These states correspond to the localized minima of the energy density.
Consequently, \eqref{ss gradient} is conventionally classified as the epitaxial growth model with slope selection (hereafter referred to as the EG-SS).

Under the periodic boundary condition, the energy functional $E(h)$ decreases with respect to the time.
Furthermore, due to its gradient structure, \eqref{ss gradient} inherently satisfies mass conservation:
\begin{equation*}
	\frac{\mathrm{d}}{\mathrm{d}t} m(t)\equiv 0,\qquad m(t)=\int_{\Omega} h(\mathbf{x},t) \,\mathrm{d}\mathbf{x}.
\end{equation*}
Without loss of generality, we therefore assume a zero-mean condition $m(t)=0$,
which facilitates the application of the Poincar\'{e} inequality and standard elliptic regularity estimates.
In this framework, $h$ physically represents the deviation between the thin film surface height and its mean.

The well-posedness and regularity of the initial-boundary-value problem associated with \eqref{ss gradient}
were investigated in \cite{li2006high,li2003thin} by perturbation analysis and Galerkin spectral approximations.
This framework was subsequently extended by Li et al. \cite{li2017gradient} to establish refined local and global well-posedness results. They also derived several lower and upper gradient bounds of the solutions in~\cite{li2017gradient}.
Parallel to these analytical developments, the asymptotic behaviors
and scaling laws governing surface roughness, characteristic mound width, and free energy have been extensively documented.
These scaling characteristics, originally observed through physical experiments
and numerical simulations \cite{ernst1994observation,krug1993surface,politi1996ehrlich,rost1997coarsening,siegert1994slope},
have subsequently been mathematically justified in \cite{kohn2003upper,li2006high,li2003thin,moldovan2000interfacial,ortiz1999continuum}.

From a computational perspective, the primary challenges in simulating EG-SS \eqref{ss gradient} are twofold, stemming from both energetic and multi-scale requirements. 
First, since energy decay is a fundamental physical characteristic governing such gradient flows,
designing numerical schemes that preserve the original energy dissipation is crucial \cite{kohn2003upper},
and any violation is prone to inducing non-physical oscillations.
Second, capturing the coarsening dynamics demands the simultaneous resolution of large spatial domains and extraordinarily long time scales \cite{ratke2002growth}.
Large domains are mandatory to extract meaningful statistical laws (such as surface roughness and mound width) and eliminate boundary artifacts,
while long-time numerical integration is indispensable to observe the coarsening process,
numerically predicting scaling laws and reaching the physical saturation regime \cite{evans2006morphological,johnson1994stable}.
Consequently, developing efficient and energy-stable algorithms for such long-time, large-scale simulations is of great importance.

The numerical investigation of EG-SS \eqref{ss gradient} was initiated in early works such as that by Li and Liu \cite{li2003thin};
nevertheless, a rigorous theoretical justification of the discrete energy stability was not available.
Over the past two decades, considerable efforts have been devoted to developing energy-stable schemes,
among which the convex splitting method and its variants represent a classic paradigm \cite{qiao2017error,wang2010unconditionally}.
By splitting the free energy into purely convex and concave parts,
these numerical schemes offer the prominent advantage of guaranteeing unconditional energy stability.
However, their practical application is heavily bottlenecked by the requirement of solving a nonlinear system at each time step,
which inevitably entails substantial computational costs.
Furthermore, extending this framework to higher-order accurate schemes remains non-trivial,
and generally compromises the primary advantage in preserving the original energy stability \cite{shen2012second}.
Other types of nonlinear schemes also suffer from similar dilemmas \cite{feng2018second,qiao2011adaptive}.

To improve computational efficiency,
various linear methods have been widely investigated for~\eqref{ss gradient}.
These include semi-implicit schemes \cite{xu2006stability},
invariant energy quadratization (IEQ) \cite{chen2018regularized,yang2017numerical},
scalar auxiliary variable (SAV) methods \cite{cheng2019highly}, order-reduction methods~\cite{qiao2012stability}, and other approaches.
Among all these linear frameworks,
the exponential time differencing (ETD)-based schemes often involve exact integration of the linear part
followed by an explicit approximation of the nonlinear term, allowing them to achieve both high accuracy and excellent efficiency.
In \cite{fu2022energy}, Fu and Yang derived the original energy dissipation law for a class of gradient flows
by using the second-order ETD Runge--Kutta (ETDRK2) scheme. They introduced a stabilization term to control the Lipschitz continuous nonlinear part.
As the first second-order linear scheme that dissipates the original energy of gradient flows,
the ETDRK2 approach was subsequently extended to arbitrarily high-order original energy-stable ETDRK schemes in \cite{fu2025higher} and \cite{liao2025average},
where the stability arguments still require an assumption on the Lipschitz continuity of the nonlinear function.
However, such an assumption is restrictive and unfortunately fails for EG-SS \eqref{ss gradient}.

For nonlinearities that are not Lipschitz continuous, such analysis is available only when the numerical solution is confined to a mesh-independent bounded set.
Therefore, the analysis implicitly relies on an \textit{a priori} $L^\infty$ bound of the numerical solution.
Existing approaches to establishing such a bound generally fall into three categories.
The first relies on the discrete maximum bound principle (MBP) \cite{du2021maximum},
as typically seen in approximations for the Allen--Cahn equation.
However, the MBP does not naturally extend to fourth-order equations like the Cahn--Hilliard equation or EG-SS~\eqref{ss gradient}.
Alternatively, one can apply a cut-off technique to the nonlinearity \cite{fu2022energy}
by modifying the potential function outside a sufficiently large domain into a quadratic growth,
though this still requires prescribing an \textit{a priori} bound beforehand.
A third strategy derives the discrete $L^\infty$ estimate
by combining convergence analysis with Sobolev's embedding inequalities \cite{li2024second,li2021convergence}.
However, this convergence-based strategy typically relies on inverse inequalities and the discrete Gronwall inequality,
at the expense of severe CFL-type constraints on the mesh sizes and error constants growing exponentially with the final time $T$,
thereby causing the theory to break down for very long time simulations.

To avoid the limited assumptions mentioned above, another important work was introduced by Xu and Tang \cite{xu2006stability}.
They incorporated a linear stabilization term with a constant coefficient $A$ to enhance the dissipation of the linear part,
which significantly increases the allowable time step size for long-time simulations compared with standard semi-implicit methods.
However, for the first-order scheme, the rigorous proof of energy stability still implicitly requires an $L^\infty$ bound on the solution gradient
to ensure that the stabilization parameter $A$ is a controllable constant. 
To completely remove the \textit{a priori} $L^\infty$-bound assumption,
Li, Qiao, and Tang \cite{li2016characterizing} introduced a powerful log-interpolation inequality via harmonic analysis in borderline spaces.
Under this refined framework, the choice of $A$ depends solely on the initial energy and physical perturbation parameters,
remaining entirely independent of any unknown bounds of the numerical solution or the time step size. 
Although higher-order schemes have been developed \cite{li2017second}, rigorous stability analyses remain restricted to modified energy functionals.

Motivated by these limitations, we develop and analyze a stabilized ETDRK2 scheme
with Fourier pseudo-spectral discretization for EG-SS~\eqref{ss gradient}.
The classical energy analysis reveals that the original energy is dissipated
provided that the stabilization parameter is chosen in terms of a uniform $L^\infty$ bound for the numerical gradient.
However, establishing such a bound is nontrivial.
The boundedness of the original energy \eqref{ss energy} yields a uniform $H^2$ bound for the numerical solution,
so that the gradient is known only in $H^1(\Omega)$, which does not embed into $L^\infty(\Omega)$ in two-dimensional case.
This issue does not arise in the analyses of the phase field crystal and Swift--Hohenberg equations in \cite{li2026global,zhang2024second},
where the energy directly yields an $L^\infty$ bound for the solution.
To close the estimate, we employ a mathematical induction argument.
Assuming energy dissipation and $H^3$ regularity at the preceding time levels,
we derive a uniform-in-time $H^3$ bound for the numerical solution.
By the two-dimensional logarithmic interpolation inequality \cite{li2016characterizing,wang2026unified},
this $H^3$ bound can be strategically encapsulated inside a logarithmic factor,
thereby yielding a required uniform $L^\infty$ bound for the numerical solution gradient.
As a result, we successfully characterize the stabilization parameter and achieve the strict, monotonic decay of the original energy.
This global-in-time stability is established completely independent of the discrete Gronwall inequality,
any Lipschitz assumptions, or pre-assumed $L^\infty$ bounds on the numerical solution.

The rest of this paper is organized as follows.
In Section 2, we review the Fourier spectral discretization and introduce the stabilized ETDRK2 numerical scheme.
A classic energy stability estimate is provided in Section 3. 
Section 4 establishes the global-in-time energy stability by deriving uniform Sobolev bounds and characterizing the stabilization parameter. 
Numerical experiments reported in Section 5 validate the spatial and temporal accuracy and illustrate the long-time coarsening dynamics. 
Some concluding remarks are presented in Section 6.

\section{Numerical scheme}

\subsection{Fourier spectral discretization}\label{Fourier spectral discre}

Let $\Omega = (0,L)^2$ be the computational domain.
Consider a uniform mesh $\Omega_N$ with grid size $\Delta x = \Delta y = \frac{L}{2N}$, where $N\in\mathbb N_+$.
Then the associated grid points are given by
\[
 \Omega_N = \{(x_i, y_j) \mid x_i = i\Delta x,\  y_j = j\Delta y,\ (i, j) \in J_N \}
\] 
with the index sets
\begin{equation*}
 	J_N = \{(i, j) \in \mathbb{Z}^2 \mid 1 \le i,\, j \le 2N\},\quad
 	\widehat{J}_N = \left\{(\ell, m) \in \mathbb{Z}^2 \mid -N+1 \le \ell,\, m \le N\right\}.
\end{equation*}
We denote by $\mathcal{M}_N$ the space of two-dimensional periodic grid functions defined on $\Omega_N$.
For any $f \in \mathcal{M}_N$, the discrete Fourier transform $\hat{f} = Pf$ is defined by \cite{shen2011spectral}
\begin{equation}\label{hatf}
	\hat{f}_{\ell m} = \frac{1}{(2N)^2} \sum_{(i,j) \in J_N} f_{ij} e^{-2\pi \mathrm{i} (\ell x_i + m y_j)/L}.
\end{equation}
The function $f$ can be reconstructed through the corresponding inverse transform $f = P^{-1}\hat{f}$,
\begin{equation}\label{dis_Fourier_expan_of_f}
	f_{ij} = \sum_{(\ell, m) \in \widehat{J}_N} \hat{f}_{\ell m} e^{2\pi \mathrm{i} (\ell x_i + m y_j)/L}.
\end{equation}
Let $\widehat{\mathcal{M}}_N = \{Pf \mid f \in \mathcal{M}_N\}$.
We define the spectral differentiation operators $\widehat{D}_x$ and $\widehat{D}_y$ on $\widehat{\mathcal{M}}_N$ as
\[
(\widehat{D}_x \hat{f})_{\ell m} = \left( \frac{2\ell\pi \mathrm{i}}{L} \right) \hat{f}_{\ell m}, \quad 
(\widehat{D}_y \hat{f})_{\ell m} = \left( \frac{2m\pi \mathrm{i}}{L} \right) \hat{f}_{\ell m}, \quad (\ell, m) \in \widehat{J}_N.
\]
Accordingly, the Fourier spectral approximations to the first and second partial derivatives can be formulated as
\[
D_x = P^{-1} \widehat{D}_x P, \quad D_y = P^{-1} \widehat{D}_y P, \quad 
D_x^2 = P^{-1} \widehat{D}_x^2 P, \quad D_y^2 = P^{-1} \widehat{D}_y^2 P.
\]

For any scalar functions $f, g \in \mathcal{M}_N$ and vector-valued functions
$\mathbf{f} = (f^1, f^2)^T, \mathbf{g} = (g^1, g^2)^T \in \mathcal{M}_N \times \mathcal{M}_N$,
the discrete gradient, divergence and Laplacian operators are defined respectively by
\[
\nabla_N f = \begin{pmatrix} D_x f \\ D_y f \end{pmatrix}, \quad 
\nabla_N \cdot \mathbf{f} = D_x f^1 + D_y f^2, \quad 
\Delta_N f = D_x^2 f + D_y^2 f.
\]
The standard discrete $L^2$ inner product $\langle\cdot, \cdot\rangle$ and its induced norm are given by
\begin{align*}
	\langle f, g \rangle &= \Delta x \Delta y \sum_{(i,j) \in J_N} f_{ij} g_{ij}, \qquad \|f\|_2 = \sqrt{\langle f, f \rangle},\\
	\langle \mathbf{f}, \mathbf{g} \rangle &= \Delta x \Delta y \sum_{(i,j) \in J_N} (f_{ij}^1 g_{ij}^1 + f_{ij}^2 g_{ij}^2), \qquad 
	\|\mathbf{f}\|_2 = \sqrt{\langle \mathbf{f}, \mathbf{f} \rangle}.
\end{align*}
Straightforward calculations yield the discrete summation-by-parts formulas.

\begin{prop}
	For any $f, g \in \mathcal{M}_N$ and $\mathbf{g} \in \mathcal{M}_N \times \mathcal{M}_N$, we have the discrete summation-by-parts formulas
	\[
	\langle f, \nabla_N \cdot \mathbf{g} \rangle = -\langle \nabla_N f, \mathbf{g} \rangle, \quad 
	\langle f, \Delta_N g \rangle = -\langle \nabla_N f, \nabla_N g \rangle = \langle \Delta_N f, g \rangle.
	\]
\end{prop}

In view of the mass conservation property of the epitaxial growth model,
we restrict our analysis to the zero-mean grid functions space without loss of generality:
\[
\mathcal{M}_N^0 = \{v \in \mathcal{M}_N \mid \langle v, 1 \rangle = 0\} = \{v \in \mathcal{M}_N \mid \hat{v}_{00} = 0\}.
\]
A function $v \in \mathcal{M}_N$ could always be mapped into $\mathcal{M}_N^0$ by the projection $v \mapsto v - \frac{1}{L^2}\langle v, 1 \rangle$.

To facilitate the analysis in later sections, we further introduce the following discrete norms:
\begin{align*}
	&\|f\|_{\infty} = \max_{(i,j) \in J_N} |f_{ij}|, \qquad 
	\|f\|_p = \Big(\Delta x \Delta y \sum_{(i,j) \in J_N} |f_{ij}|^p\Big)^{\frac{1}{p}},\quad 1\le p <\infty, \\
	&\|f\|_{H_N^1}^2 = \|f\|_{2}^2 + \|\nabla_{N} f\|_{2}^2, \quad 
	\|f\|_{H_N^2}^2 = \|f\|_{H_N^1}^2 + \|\Delta_{N} f\|_{2}^2, \quad
	\|f\|_{H_N^3}^2 = \|f\|_{H_N^2}^2 + \|\nabla_{N}\Delta_{N} f\|_{2}^2.
\end{align*}

Let $\mathcal{B}_N$ be the space of trigonometric polynomials in $x$ and $y$ of degree up to $N$.
For any grid function $f\in\mathcal{M}_N$, we define the Fourier interpolation operator $\mathcal{I}_N:\mathcal{M}_N\to\mathcal{B}_N$ by
\begin{equation*}
	(\mathcal{I}_N f)(x,y)=\sum_{(\ell,m)\in\widehat{J}_N} \hat{f}_{\ell m} e^{2\pi\mathrm i(\ell x+my)/L}, \quad (x,y)\in\Omega.
\end{equation*}
The right-hand side gives the unique trigonometric polynomial in $\mathcal B_N$ that interpolates $f$ at all grid points,
namely, $(\mathcal{I}_N f)(x_i,y_j)=f_{ij}$ for all $(i,j)\in J_N$.

\begin{lemma}\label{fourier_interpolation_isometry}
	For any $v,w\in\mathcal{B}_N$, the following exact quadrature identity holds:
	\begin{equation}\label{fourier_interpolation_isometry1}
	(v,w)_{L^2(\Omega)}=\Delta x\Delta y\sum_{(i,j)\in J_N} v(x_i,y_j) w(x_i,y_j),
	\end{equation}
	where $(\cdot,\cdot)_{L^2(\Omega)}$ represents the standard $L^2$ inner product in $\Omega$.
	Consequently, for any $f,g\in\mathcal{M}_N$,
	\begin{equation}\label{fourier_interpolation_isometry2}
	(\mathcal{I}_N f,\mathcal{I}_N g)_{L^2(\Omega)}=\langle f,g\rangle.
	\end{equation}
	Moreover, for any $k\in\mathbb{N}_+$ and any $f\in\mathcal{M}_N$, the continuous Fourier extension $\mathcal{I}_N f$ satisfies
	\begin{equation*}
	\|f\|_{H_N^k} =	\|\mathcal{I}_N f\|_{H^k(\Omega)}.
	\end{equation*}
\end{lemma}

\begin{proof}
The quadrature identity \eqref{fourier_interpolation_isometry1} follows directly from Parseval's identity,
or equivalently from the orthogonality of the Fourier basis, at both the discrete and continuous levels. 
Then, \eqref{fourier_interpolation_isometry2} is a natural result of \eqref{fourier_interpolation_isometry1} by the definition of $\mathcal{I}_N$.

For $0\leq m\leq k$, the spectral differentiation commutes with the Fourier interpolation operator in the sense that
\[
\mathcal{I}_N (D_\omega^m f) = \partial_\omega^m (\mathcal{I}_N f),	
\]
where $\partial_\omega$ represents the partial derivative with respect to the variable $\omega$ (i.e., $x$ or $y$).
Applying the identity \eqref{fourier_interpolation_isometry2} yields
\[
	\|\nabla_N^mf\|_2 = \|\mathcal{I}_N (\nabla_N^m f)\|_{L^2(\Omega)} = \|\nabla^m (\mathcal{I}_N f)\|_{L^2(\Omega)}.
\]
Summing the squared equalities over $m=0,1,\dots,k$ completes the proof.
\end{proof}

\begin{lemma}\label{4norm_infty}
	Let $f$ be a scalar- or vector-valued grid function, then
	\[
	\|f\|_\infty\leq\|\mathcal{I}_N f\|_{L^\infty(\Omega)},\qquad
	\|f\|_4\leq\sqrt{2}\,\|\mathcal{I}_N f\|_{L^4(\Omega)}.
	\]
\end{lemma}

\begin{proof}
The first inequality follows from $f_{ij}=(\mathcal{I}_N f)(x_i,y_j)$.
For the second, $|\mathcal{I}_N f|^2$ has Fourier frequencies in $\{-2N+1,\ldots,2N-1\}^2$.
On the $(2N)^2$ grid, at most four such frequencies alias to any one discrete frequency.
Discrete and continuous Parseval's identities and the Cauchy--Schwarz inequality thus yield
	\(
	\|f\|_4^4\leq 4\|\mathcal{I}_N f\|_{L^4(\Omega)}^4.
	\)
\end{proof}

\subsection{Exponential time differencing scheme}

Given a stabilization parameter $\kappa>0$, we add and subtract the term $\kappa\Delta h$ on the right-hand side of \eqref{ss gradient}
and decompose the equation into its linear and nonlinear components as
\begin{equation}\label{ss gr kappa}
	\frac{\partial h}{\partial t} = -\delta\Delta^2 h+\kappa\Delta h
	+\nabla\cdot[(\abs{\nabla h}^2-1)\nabla h]-\kappa\Delta h,\qquad h|_{t=0}=h_{0}.
\end{equation}
Here, $\kappa$ is artificially introduced to facilitate the derivation of discrete energy estimates.
As stated before, we assume without loss of generality that the initial data $h_{0}$ satisfies zero-mean property.
Applying the Fourier spectral discretization to \eqref{ss gr kappa} yields the semi-discrete system
\begin{equation}\label{ss}
	\frac{\mathrm{d} h}{\mathrm{d} t} = -L_{\kappa}h + f_{\kappa}(h),
\end{equation}
where $L_{\kappa} = \delta\Delta_{N}^2 - \kappa\Delta_{N}$ and $f_{\kappa}(h) = \nabla_{N}\cdot[(\abs{\nabla_{N} h}^2-1)\nabla_{N} h]-\kappa\Delta_{N} h$.
Let $t^n=n\tau$ with time step size $\tau>0$. By the variation-of-constants formula, the exact solution of \eqref{ss} satisfies
\begin{equation*}
	h(t^{n+1}) = e^{-\tau L_{\kappa}}h(t^n) + \int_{0}^{\tau}e^{-(\tau-s)L_{\kappa}}f_{\kappa}(h(t^{n}+s))\,\mathrm{d}s.
\end{equation*}
Approximating the nonlinear term by its left-endpoint value leads to the first-order stabilized ETD (sETD1) scheme:
\begin{equation}\label{sETD1}
	\begin{aligned}
		h^{n+1} & = e^{-\tau L_{\kappa}}h^n+\int_{0}^{\tau}e^{-(\tau-s)L_{\kappa}}f_{\kappa}(h^n)\,\mathrm{d}s\\
		        & = \phi_{0}(\tau L_{\kappa})h^n+\tau\phi_{1}(\tau L_{\kappa})f_{\kappa}(h^n).
	\end{aligned}
\end{equation}
The second-order stabilized ETD Runge--Kutta (sETDRK2) scheme consists of two stages at each time step:
\begin{subequations}\label{sETDRK2}
	\begin{align}
		\tilde{h}^{n+1} & = \phi_{0}(\tau L_{\kappa})h^n + \tau\phi_{1}(\tau L_{\kappa})f_{\kappa}(h^n),\label{sETDRK2_1}\\
		h^{n+1} & = \phi_{0}(\tau L_{\kappa})h^n
		            +\int_{0}^{\tau}e^{-(\tau-s)L_{\kappa}}\left[\left(1-\frac{s}{\tau}\right)f_{\kappa}(h^n)
		            +\frac{s}{\tau}f_{\kappa}(\tilde{h}^{n+1})\right]\mathrm{d}s\nonumber\\
		        & = \tilde{h}^{n+1}+\tau\phi_2(\tau L_{\kappa})(f_{\kappa}(\tilde{h}^{n+1})-f_{\kappa}(h^n)).\label{sETDRK2_2}
	\end{align}
\end{subequations}
In the schemes, the $\phi$-functions are introduced as
\begin{equation}\label{phi functions}
	\phi_{0}(a) = e^{-a},\quad \phi_{1}(a) = \frac{1-e^{-a}}{a},\quad \phi_{2}(a) = \frac{1-\phi_{1}(a)}{a}= \frac{a-(1-e^{-a})}{a^2},\quad a>0,  
\end{equation}
with $\phi_1(0) = 1$ and $\phi_2(0) = \frac12$ by passing the limits as $a$ goes to zero.

\begin{lemma}[\cite{li2026global}]\label{phi_es}
{\rm (1)} $\phi_{i}(a)$ is decreasing, for $i = 0,\,1,\,2$;

{\rm (2)} $0<\phi_{1}(a)\le 1,\  0 < \phi_{2}(a) \le \frac{1}{2}$, and $0<\frac{\phi_{2}(a)}{\phi_{1}(a)}\le 1,\,\forall\,  a>0$.
\end{lemma}

\begin{remark}\label{rmk_phi}
Although the operator representations of the $\phi$-functions involve $L_\kappa^{-1}$, the schemes \eqref{sETD1} and \eqref{sETDRK2} are well defined on $\mathcal{M}_N^0$.
Indeed, the discrete summation-by-parts formula implies that $\langle f_\kappa(v),1\rangle=0$, and hence $f_\kappa(v)\in\mathcal{M}_N^0$ for any $v\in\mathcal{M}_N$.
Since $L_\kappa$ is invertible on $\mathcal{M}_N^0$,
the operator actions $\phi_1(\tau L_\kappa)f_\kappa(h^n)$ and $\phi_2(\tau L_\kappa)\bigl(f_\kappa(\tilde h^{n+1})-f_\kappa(h^n)\bigr)$ are well defined.
\end{remark}

\section{Classical energy stability estimate}

The spatial discrete version of the energy functional is defined as
\begin{equation}\label{discrete ener}
	E_{N}(h) = \frac{\delta}{2}\|\Delta_{N} h\|_{2}^2
	           + \frac{1}{4}\|\abs{\nabla_{N} h}^2-1\|_2^2, \qquad h\in\mathcal{M}_{N}.
\end{equation}
The following lemma estimates the difference in discrete energy between two grid functions.

\begin{lemma}\label{ev-eu}
	For any $u, v\in\mathcal{M}_{N}$, let $m_{0} = \max \{\|\nabla_{N} u\|_{\infty},\|\nabla_{N} v\|_{\infty}\}$; then we have
	\begin{equation}\label{ev-eu1}
		E_{N}(v)-E_{N}(u)+\left(\frac{1}{2}+\kappa-3m_{0}^2\right)\|\nabla_{N}(v-u)\|_{2}^{2}
		\le \langle v-u,L_{\kappa}v-f_{\kappa}(u) \rangle-\frac{\delta}{2}\|\Delta_{N}(v-u)\|_{2}^2.
	\end{equation}
\end{lemma}

\begin{proof}
A similar result was obtained in \cite{li2016characterizing}; for the sake of completeness, we briefly outline the main steps of the proof.
	
For the linear part in energy \eqref{discrete ener}, a direct calculation yields
	\begin{equation}\label{ev-eu-pf1}
			\frac{\delta}{2}\|\Delta_{N}v\|_{2}^{2}-\frac{\delta}{2}\|\Delta_{N}u\|_{2}^{2}
			= \langle v-u,L_{\kappa}v \rangle
			  - \frac{\delta}{2}\|\Delta_{N}v-\Delta_{N}u\|_{2}^{2}
			  + \langle v-u,\kappa\Delta_{N}v \rangle.
	\end{equation}
	
Regarding the nonlinear contribution, denote 
	\begin{equation*}
		G(z) = \frac{1}{4}(\abs{z}^2 - 1)^2,\quad 
		g(z) = \nabla G(z) = (\abs{z}^2 - 1)z,\quad z\in\mathbb{R}^2,
	\end{equation*}
and by Taylor expansion, we obtain
	\begin{equation}\label{G diff}
		\begin{split}
			&\bigl\langle G(\nabla_{N}v) - G(\nabla_{N}u), 1 \bigr\rangle
			= \bigl\langle g(\nabla_{N} u), \nabla_{N} v - \nabla_{N} u \bigr\rangle \\
			&\qquad + \Biggl\langle \sum_{i,j=1}^2 D_i (v - u) D_j (v - u) \int_0^1 (D_{ij} G) \bigl(\nabla_{N} u + s(\nabla_{N} v - \nabla_{N} u)\bigr) (1 - s) \,\mathrm{d}s, \, 1 \Biggr\rangle.
		\end{split}
	\end{equation}
Using the discrete summation-by-parts formula and the expression of $f_{\kappa}$, the first two terms on the right-hand side of \eqref{G diff} can be reformulated as
	\begin{equation}\label{ev-eu-pf2}
		\begin{split}
		     \langle g(\nabla_{N} u),\nabla_{N} v - \nabla_{N} u \rangle
		    =& -\langle v-u,\nabla_{N}\cdot g(\nabla_{N} u) \rangle\\
		    =& -\langle v-u,f_{\kappa}(u)\rangle - \langle v-u,\kappa \Delta_{N}u \rangle\\
		    =& -\langle v-u,f_{\kappa}(u)\rangle - \kappa\|\nabla_{N}(v-u)\|_{2}^{2}
		       -\langle v-u, \kappa\Delta_{N}v \rangle.
		\end{split}
	\end{equation}
To estimate the Hessian term, we define $\tilde{G}(z) = \frac{1}{4}|z|^4$. Since $(D_{ij} \tilde{G})(z) = |z|^2 \delta_{ij} + 2z_i z_j$, it admits a point-wise bound $|(D_{ij}\tilde{G})(z)|\le 3|z|^2,\, i,j=1,2$ and
	\begin{equation*}
		\|(D_{ij} \tilde{G})(\nabla_{N} u + s(\nabla_{N} v - \nabla_{N} u))\|_{\infty}
		\le 3\max\{\|\nabla_{N}u\|_{\infty}^{2},\|\nabla_{N}v\|_{\infty}^{2}\}.
	\end{equation*}
Noting that $D_{ij}G(z) = D_{ij}\tilde{G}(z)-\delta_{ij}$, it can be estimated that
	\begin{align}
			 & \Bigg\langle \sum_{i,j=1}^2 D_i (v - u) D_j (v - u)
			            \int_0^1 (D_{ij} G)(\nabla_{N} u + s(\nabla_{N} v - \nabla_{N} u))(1 - s) \,\mathrm{d}s, 1 \Bigg\rangle \nonumber \\
		   = & \sum_{i,j=1}^2\langle D_i (v - u) D_j (v - u)
		          \int_0^1 (D_{ij} \tilde{G})(\nabla_{N} u + s(\nabla_{N} v - \nabla_{N} u))(1 - s) \,\mathrm{d}s, 1 \rangle
		      - \frac{1}{2}\|\nabla_{N}(v-u)\|_{2}^2 \nonumber \\
		   \le & \ 3\|\nabla_{N}(v-u)\|_{2}^2\max\{\|\nabla_{N}u\|_{\infty}^2,\,\|\nabla_{N}v\|_{\infty}^2\}
		         - \frac{1}{2}\|\nabla_{N}(v-u)\|_{2}^2. \label{ev-eu-pf3}
	\end{align}
	
    Combining \eqref{ev-eu-pf1}, \eqref{ev-eu-pf2}, and \eqref{ev-eu-pf3}, we obtain
	\begin{equation*}
			E_{N}(v) - E_{N}(u)
		   \le \langle v-u,L_{\kappa}v-f_{\kappa}(u)\rangle
		     - \frac{\delta}{2}\|\Delta_{N}(v-u)\|_{2}^{2}
		     - \left(\frac{1}{2}+\kappa-3m_{0}^2\right) \|\nabla_{N}(v-u)\|_{2}^2,
	\end{equation*}
	where $m_{0} = \max\{\|\nabla_{N}u\|_{\infty},\,\|\nabla_{N}v\|_{\infty}\}$.
	This immediately gives the desired result \eqref{ev-eu1}.
\end{proof}

To avoid unnecessary repetition, we only present the analysis for the second-order scheme \eqref{sETDRK2}.
Relevant discussions about sETD1 are theoretically within this framework.
The energy stability of the sETDRK2 scheme is established by the following theorem.

\begin{theorem}\label{energy decay theorem}
	Under the condition that
	\begin{equation}\label{kappa conditon}
		\kappa\ge 3M_{0}^2-\frac{1}{2},\quad
		\text{where}\; 
		M_{0}=\max\{ \|\nabla_{N}h^n\|_{\infty},\,\|\nabla_{N}\tilde{h}^{n+1}\|_{\infty},\,\|\nabla_{N}h^{n+1}\|_{\infty} \},
	\end{equation}
	the numerical solution $\{h^n\}_{n\ge 0}$ generated by the sETDRK2 scheme \eqref{sETDRK2} satisfies the discrete energy dissipation law $E_{N}(h^{n+1})\le E_{N}(h^{n})$.
\end{theorem}

\begin{proof}
Since $\kappa$ satisfies \eqref{kappa conditon}, setting $v = \tilde{h}^{n+1}$ and $u = h^n$ in Lemma \ref{ev-eu} yields
\begin{equation}\label{pre_ener_1}
	E_{N}(\tilde{h}^{n+1}) - E_{N}(h^n) \le \langle \tilde{h}^{n+1} - h^n, L_\kappa\tilde{h}^{n+1}-f_\kappa(h^n) \rangle.
\end{equation}
By \eqref{sETDRK2_1}, the term $L_\kappa \tilde{h}^{n+1} - f_\kappa(h^n)$ can be reformulated as
\begin{equation}\label{L-f_1}
	\begin{split}
		    L_\kappa \tilde{h}^{n+1} - f_\kappa(h^n)
		& = L_\kappa(\tilde{h}^{n+1} - h^n)-(I-e^{-\tau L_{\kappa}})^{-1}L_{\kappa}(\tilde{h}^{n+1}-h^n)\\
		& = \tau^{-1}g_1(\tau L_{\kappa})(\tilde{h}^{n+1}-h^n),
	\end{split}
\end{equation}
where $g_1(\tau L_{\kappa})$ is defined as $g_1(a) := a + (e^{-a} - 1)^{-1}a$. Substituting \eqref{L-f_1} into \eqref{pre_ener_1}, we obtain
\begin{equation}\label{ener diff 1}
	    E_{N}(\tilde{h}^{n+1}) - E_{N}(h^n) 
	\le \tau^{-1}\langle \tilde{h}^{n+1}-h^n, g_1(\tau L_\kappa)(\tilde{h}^{n+1} - h^n) \rangle.
\end{equation}
Similarly, setting $v = h^{n+1}$ and $u = \tilde{h}^{n+1}$ in Lemma \ref{ev-eu} gives
\begin{equation*}
	    E_{N}(h^{n+1})-E_{N}(\tilde{h}^{n+1}) 
	\le \langle h^{n+1}-\tilde{h}^{n+1}, L_\kappa h^{n+1}-f_\kappa(\tilde{h}^{n+1}) \rangle.
\end{equation*}
Rearranging \eqref{sETDRK2_2} and utilizing the identity in \eqref{L-f_1}, we derive
\begin{equation*}
	\begin{aligned}
		   L_\kappa h^{n+1} - f_\kappa(\tilde{h}^{n+1}) 
		&= L_\kappa h^{n+1} -\tau^{-1}\phi_2(\tau L_{\kappa})^{-1}(h^{n+1}-\tilde{h}^{n+1})-f_{\kappa}(h^n) \\
		&= [L_\kappa-\tau^{-1}\phi_2(\tau L_{\kappa})^{-1}](h^{n+1}-\tilde{h}^{n+1})+L_\kappa\tilde{h}^{n+1}-f_{\kappa}(h^n)\\
		&= \tau^{-1}g_2(\tau L_\kappa)(h^{n+1}-\tilde{h}^{n+1})+\tau^{-1}g_1(\tau L_\kappa)(\tilde{h}^{n+1}-h^{n}),
	\end{aligned}
\end{equation*}
where $g_2(a) := a - a^2(e^{-a}+a-1)^{-1}$.
As a result, 
\begin{equation}\label{ener diff 2}
	\begin{aligned} 
		E_{N}(h^{n+1}) - E_{N}(\tilde{h}^{n+1}) \le 
		&\ \tau^{-1} \langle h^{n+1} - \tilde{h}^{n+1}, g_2(\tau L_\kappa)(h^{n+1} - \tilde{h}^{n+1}) \rangle \\ 
		& + \tau^{-1} \langle h^{n+1} - \tilde{h}^{n+1}, g_1(\tau L_\kappa)(\tilde{h}^{n+1} - h^n) \rangle. 
	\end{aligned}
\end{equation}
Adding \eqref{ener diff 1} and \eqref{ener diff 2}, and employing the identity
\begin{equation*}
	\begin{aligned}
		\langle h^{n+1} - \tilde{h}^{n+1}, g_1(\tau L_\kappa)(\tilde{h}^{n+1} - h^n) \rangle
		&= \frac{1}{2} \langle h^{n+1}-h^{n}, g_1(\tau L_\kappa)(h^{n+1}-h^{n}) \rangle \\
		&\quad - \frac{1}{2} \langle h^{n+1} - \tilde{h}^{n+1}, g_1(\tau L_\kappa)(h^{n+1}-\tilde{h}^{n+1}) \rangle \\
		&\quad - \frac{1}{2} \langle \tilde{h}^{n+1} - h^{n}, g_1(\tau L_\kappa)(\tilde{h}^{n+1} - h^n) \rangle,
	\end{aligned}
\end{equation*}
we arrive at the following estimate for discrete energy difference
\begin{equation*}
	\begin{aligned}
		E_{N}(h^{n+1}) - E_{N}(h^n) \le 
		&\ \frac{1}{2\tau} \langle h^{n+1} - \tilde{h}^{n+1}, g_3(\tau L_\kappa)(h^{n+1} - \tilde{h}^{n+1}) \rangle \\
		&+\frac{1}{2\tau} \langle \tilde{h}^{n+1} - h^{n}, g_1(\tau L_\kappa)(\tilde{h}^{n+1} - h^n) \rangle\\
		&+\frac{1}{2\tau} \langle h^{n+1}-h^{n}, g_1(\tau L_\kappa)(h^{n+1}-h^{n}) \rangle,
	\end{aligned}
\end{equation*}
where $g_3(\tau L_\kappa)$ is determined by
\begin{equation*}
	g_3(a) := 2g_2(a) - g_1(a) = a - \frac{a}{e^{-a} - 1} - \frac{2a^2}{e^{-a} + a- 1}.
\end{equation*}
A rigorous analysis of $g_1(a) $ and $g_3(a)$ reveals that both functions remain negative for any $a > 0$.
Since $\tau L_\kappa$ is positive definite on the zero-mean space $\mathcal{M}_N^0$, it follows that $g_1(\tau L_\kappa)$ and $g_3(\tau L_\kappa)$ are negative definite operators. This completes the proof.
\end{proof}

\section{Global-in-time energy stability analysis}

In this section, we establish the global-in-time energy stability for the sETDRK2 scheme \eqref{sETDRK2},
in the similar spirit to the analysis in \cite{li2026global}.
A direct analysis is performed on the discrete system to derive $H^2$ estimates together with uniform-in-time $H^3$ bounds for the numerical solution.
By virtue of a log-interpolation-embedding inequality in 2D space, we obtain the uniform-in-time bound for the $L^{\infty}$-norm of the discrete gradient,
which is required in the stability condition in Theorem \ref{energy decay theorem}.
This in turn ensures the global-in-time energy stability of the sETDRK2 scheme. 

For convenience of notation, we introduce 
\[
f_{0}(u) = \nabla_{N}\cdot[(|\nabla_{N} u|^2-1)\nabla_{N} u],
\]
namely, the nonlinear operator without the stabilization term.

\subsection{Related operators in the Fourier space and preliminary estimates}

To facilitate the global-in-time energy stability analysis, we introduce the linear operators
\begin{align*}
	\mathcal{A}_{1} &= \phi_1(\tau L_\kappa) = (\tau L_\kappa)^{-1}(I - e^{-\tau L_\kappa}),\\
	\mathcal{A}_{2} &= \phi_2(\tau L_\kappa) = (\tau L_\kappa)^{-1}(I - \mathcal{A}_{1}),
\end{align*}
where the $\phi$-functions are defined in \eqref{phi functions}.
According to Remark \ref{rmk_phi},
$\mathcal{A}_{1}$ and $\mathcal{A}_{2}$ are only defined on the subspace $\mathcal{M}_N^0$, on which $L_\kappa$ is positive definite.
Lemma \ref{phi_es} implies that
$\mathcal{A}_{1}$ is invertible and its square root $\mathcal{A}_{1}^{\frac12}$ is well defined. 
Moreover, $\mathcal{A}_{1}^{\frac12}$ commutes with all discrete differential operator,
so that the following identities hold for any $f,g\in\mathcal{M}_N^0$:
\begin{align}
 &\langle f, \mathcal{A}_{1} g \rangle = \langle \mathcal{A}_{1}^{\frac12} f, \mathcal{A}_{1}^{\frac12} g \rangle,\label{G1/2 part}\\
 &\langle f, \mathcal{A}_{2} g \rangle = \langle \mathcal{A}_{1}^{\frac12} f, \mathcal{A}_{1}^{-\frac12}\mathcal{A}_{2} g \rangle.\label{G134}
\end{align}
The propositions below summarize the estimates that will be repeatedly required for the subsequent analysis.\
Detailed proofs are provided in the Appendices.

\begin{prop}\label{G_fun_es_prop}
	For any grid function $f\in\mathcal{M}_N^0$, the following estimates hold:
	\begin{align}
		& \|\mathcal{A}_{1}^{\frac12} f\|_2 \le \|f\|_2, \quad 
		  \|\mathcal{A}_{2}^{\frac12} f\|_2 \le \frac{1}{\sqrt{2}}\|f\|_2, \quad 
		  \|\mathcal{A}_{1}^{-1}\mathcal{A}_{2} f\|_2 \le \|f\|_2,\label{gn12_es}\\
		& \langle L_\kappa f, f \rangle = \|L_\kappa^{\frac12} f\|_2^2
		 = \delta\|\Delta_{N} f\|_2^2+\kappa\|\nabla_{N} f\|_2^2, \label{gn6_es}\\
		& \|\nabla_{N}f\|_2\le \|f\|_2^{\frac{2}{3}}\|\nabla_{N}\Delta_{N}f\|_2^{\frac{1}{3}}.\label{weig sob}
	\end{align}
\end{prop}

\begin{prop}[\cite{li2026global}]\label{gn56_es_prop}
	For any $f, g \in\mathcal{M}_N$, we have
	\begin{equation}
		 \tau \langle \mathcal{A}_{1} L_\kappa f, e^{-\tau L_{\kappa}} f \rangle 
	   + \|g-e^{-\tau L_{\kappa}} f\|_2^2 
		 \ge \tau\|\mathcal{A}_{1}^{\frac12}L_{\kappa}^{\frac12} g \|_2^2.\label{gn6_es_prop}
	\end{equation}
\end{prop}

\begin{prop}\label{extra_es_G}
	Under the time-step constraints $\tau\delta\le 1$ and $\tau\kappa\le 1$, there exists a domain-dependent constant $C_\Omega>0$ such that
	\begin{equation*}
		\|\Delta_{N} f\|_2^2\ge C_{\Omega}\|\mathcal{A}_{1}^{-\frac12} f\|_2^2,\qquad f\in\mathcal{M}_N^0.
	\end{equation*}
	The constant $C_\Omega$ remains independent of $\tau$, $\Delta x,\, \Delta y$, $\delta$ and $\kappa$.
\end{prop}

Throughout the analysis, we always use the notation $C_\Omega$ to represent some constant depending only on the domain,
while its value may be different by context.

In later sections, we will use (sometimes without explicit mentioning) the following interpolation inequality.

\begin{lemma}[\cite{brezis1980note,li2016characterizing}]\label{origin log interpolation}
	For $s > 1$ and any $f \in H^s(\Omega)$ with zero mean, the log-interpolation-embedding inequality holds in 2D space
	\begin{equation*}
		\|f\|_{L^{\infty}(\Omega)} \le 1 + C_s \|f\|_{H^1(\Omega)} \log(\|f\|_{H^s(\Omega)}+3),
	\end{equation*}
	where $C_s > 0$ is an absolute constant depending only on $s$.
\end{lemma}

For any $f\in\mathcal{M}_N$,
by specifying $s=\frac{3}{2}$ and applying Lemma~\ref{origin log interpolation} to $\nabla \mathcal{I}_N f$,
which has zero mean over $\Omega$, we obtain
\begin{equation}\label{interpolation ineq}
	\begin{split}
		\|\nabla_N f\|_\infty
		&\leq \|\nabla \mathcal{I}_N f\|_{L^\infty(\Omega)} \\
		&\leq 1+\hat{C}_1\|\nabla \mathcal{I}_N f\|_{H^1(\Omega)}\log\left(\|\nabla \mathcal{I}_N f\|_{H^{\frac{3}{2}}(\Omega)}+3\right)\\
		&\leq 1+\hat{C}_1\|\mathcal{I}_N f\|_{H^2(\Omega)}\log\left(\|\mathcal{I}_N f\|_{H^{\frac{5}{2}}(\Omega)}+3\right)\\
		&\leq 1+\hat{C}_1\|\mathcal{I}_N f\|_{H^2(\Omega)}\log\left(\hat{C}_0\|\mathcal{I}_N f\|_{H^2(\Omega)}^{\frac12}\|\mathcal{I}_N f\|_{H^3(\Omega)}^{\frac12}+3\right)\\
		&\leq 1+\hat{C}_1\|\mathcal{I}_N f\|_{H^2(\Omega)}\log\left(\hat{C}_0\|\mathcal{I}_N f\|_{H^3(\Omega)}+3 \right)\\
		&\leq 1+\hat{C}_1\|f\|_{H_N^2}\left(\log\bigl(\|f\|_{H_N^3}+3\bigr)+\log\hat{C}_2\right),
	\end{split}
\end{equation}
where $\hat{C}_2 = \max\{1,\hat{C}_0\}$ is an absolute constant. Here, the first inequality follows from Lemma~\ref{4norm_infty}, the fourth inequality follows from the Gagliardo--Nirenberg inequality, and the final equality follows from Lemma~\ref{fourier_interpolation_isometry}.

To supplement the nonlinear analysis, we recall the discrete elliptic regularity results.

\begin{lemma}[Elliptic regularity]
	 For any $f\in\mathcal{M}_N^0$, we have
	 \begin{equation}
	 	\|f\|_{H_N^2}\le C_\Omega\|\Delta_{N}f\|_{2},\qquad 
	 	\|f\|_{H_N^3}\le C_\Omega\|\nabla_{N}\Delta_{N}f\|_{2}.\label{elliptic regularity}
	 \end{equation}
\end{lemma}

Finally, we establish estimates for the purely nonlinear term $f_0(u)$.

\begin{lemma}\label{nonlinear es}
	For any $u\in\mathcal{M}_N^0$, the following nonlinear estimates hold:
	\begin{align}
		& \|f_{0}(u)\|_2 
		\le C_\Omega\left(3\|\nabla_{N}u\|_{\infty}^{2}+1\right)\|\Delta_{N}u\|_{2},\label{nab_f_es}\\
		& \|\nabla_{N}f_{0}(u)\|_2 
		\le C_\Omega\left(\|\nabla_{N}u\|_{\infty}^{2}+\|u\|_{H_N^2}\|\nabla_{N}u\|_{\infty}+1\right)\|\nabla_{N}\Delta_{N}u\|_{2}.\label{nabnab_f_es}
	\end{align}
\end{lemma}

\begin{proof}
	By direct expansion and repeated applications of H\"{o}lder's inequality, we have
	\begin{equation*}
		\begin{split}
			   \|f_{0}(u)\|_2
			& = \|\nabla_{N}\cdot(|\nabla_{N} u|^2\nabla_{N} u)-\Delta_{N}u\|_2\\
			& \le \|\nabla_{N}\cdot(|\nabla_{N} u|^2\nabla_{N} u)\|_2+\|\Delta_{N}u\|_2\\
			& \le 2\|(\nabla_{N}u)^{T}\cdot\nabla_{N}\nabla_{N}u\cdot\nabla_{N}u\|_2
			  + \||\nabla_{N}u|^2\Delta_{N}u\|_{2}+\|\Delta_{N}u\|_{2}\\
			& \le 2\|\nabla_{N}u\|_{\infty}^{2}\|\nabla_{N}\nabla_{N}u\|_{2}
			  + \|\nabla_{N}u\|_{\infty}^{2}\|\Delta_{N}u\|_{2}+\|\Delta_{N}u\|_{2}\\
			& \le C_\Omega\left(3\|\nabla_{N}u\|_{\infty}^{2}+1\right)\|\Delta_{N}u\|_{2},
		\end{split}
	\end{equation*}
	which proves \eqref{nab_f_es}.
	Next, a direct expansion yields
	\begin{equation}\label{expan_nabnab}
			\|\nabla_{N}f_{0}(u)\|_2
			\le C_\Omega(\|\nabla_{N} u\|_{\infty}^2\|\nabla_{N} u\|_{H_N^2}+\|\nabla_{N}\nabla_{N} u\|_{4}^{2}\|\nabla_{N} u\|_{\infty}+\|\nabla_{N}\Delta_{N} u\|_{2}).
	\end{equation}
	Invoking Lemma~\ref{4norm_infty}, the 2D Sobolev embedding, and the Gagliardo--Nirenberg inequality, we obtain
	\begin{equation*}
    \begin{aligned}
			\|\nabla_N\nabla_N u\|_4
			\leq C_\Omega\|\nabla\nabla \mathcal{I}_N u\|_{L^4(\Omega)}
		&	\leq C_\Omega\|\nabla\nabla \mathcal{I}_N u\|_{H^{\frac{1}{2}}(\Omega)}\\
		&	\leq C_\Omega\|\mathcal{I}_N u\|_{H^2(\Omega)}^{\frac{1}{2}}\|\mathcal{I}_N u\|_{H^3(\Omega)}^{\frac{1}{2}}
			=C_\Omega\|u\|_{H_N^2}^{\frac{1}{2}}\|u\|_{H_N^3}^{\frac{1}{2}}.
    \end{aligned}
	\end{equation*}
	Substituting into \eqref{expan_nabnab} results in
	\begin{equation*}
		\begin{split}
			    \|\nabla_{N}f_0(u)\|_2
			&\le C_\Omega(\|\nabla_{N} u\|_{\infty}^2\|\nabla_{N} u\|_{H_N^2}+\|u\|_{H_N^2}\|u\|_{H_N^3}\|\nabla_{N} u\|_{\infty}+\|u\|_{H_N^3})\\
			&\le C_\Omega\left(\|\nabla_{N}u\|_{\infty}^{2}+\|\Delta_{N}u\|_{2}\|\nabla_{N}u\|_{\infty}+1\right)\|\nabla_{N}\Delta_{N}u\|_{2},
		\end{split}
	\end{equation*}
	which completes the proof of \eqref{nabnab_f_es}.
\end{proof}

\subsection{\textit{A priori} assumptions}

To establish the global-in-time energy stability analysis, we employ an inductive argument. Suppose that at the previous time step $t^n$, the numerical solution $h^n$ satisfies the \textit{a priori} energy bound:
\begin{equation}\label{ener decay assum}
	E_{N}(h^{n}) \le E_{N}(h^{0})=:E_{0}.
\end{equation}
This assumption will later be recovered for $h^{n+1}$ to close the induction. 
From the definition of the discrete energy functional \eqref{discrete ener}, \eqref{ener decay assum} directly yields a bound for the discrete $L^2$ norm of the Laplacian
\begin{equation*}
	\|\Delta_{N}h^n\|_{2}^{2} \le \frac{2E_{0}}{\delta}.
\end{equation*}
By invoking the elliptic regularity estimate \eqref{elliptic regularity}, we get the discrete $H^2$ bound for $h^n$:
\begin{equation}\label{hnH2}
	    \|h^{n}\|_{H_N^2} 
	\le C_\Omega\|\Delta_{N}h^n\|_{2}
	\le C_\Omega\sqrt{\frac{2E_{0}}{\delta}}
	=:\tilde{C}_{0}.
\end{equation}
Furthermore, to derive a uniform $H^3$ estimate, we additionally assume that the initial data $h^{0}$ possess sufficient regularity and that the solution at the previous time step satisfies
\begin{equation}\label{hnH3}
	\|\mathcal{A}_{1}^{-\frac12}\nabla_{N}\Delta_{N} h^{n}\|_{2}
	\le B^{*} \le \delta^{-4},
\end{equation}
where $B^{*}$ is a constant depending solely on the initial data, the domain $\Omega$, and the parameters $\delta$ and $\kappa$,
but remaining independent of $\tau$, $\Delta x$, $\Delta y$, and the final time $T$.
In view of the first estimate in \eqref{gn12_es}, this assumption implies $H^3$ regularity requirement for $h^n$. This hypothesis will also be rigorously justified in the subsequent analysis. 

For sufficiently small $\delta$,
we utilize the log-interpolation-embedding inequality \eqref{interpolation ineq} to estimate the discrete $L^\infty$ norm of the discrete gradient at $t^n$:
\begin{equation}\label{inf_hn}
	\begin{split}
	\|\nabla_{N} h^n\|_\infty 	
	& \le 1 + \hat{C}_1 \|h^n\|_{H_N^2} \left(\log (\|h^n\|_{H_N^3} + 3)  + \log \hat{C}_2\right)\\
	& \le 1 + \hat{C}_1 \tilde{C}_{0} \left(\log (C_\Omega \delta^{-4} + 3)  + \log \hat{C}_2\right)\\
	& \le 1 + \hat{C}_1 \tilde{C}_{0} \left(\log (\delta^{-4}) + \log (C_\Omega+3)  + \log \hat{C}_2\right)\\
	& = 1 + \hat{C}_1 \tilde{C}_{0} \left(4|\log \delta| + \log \big(\hat{C}_2(C_\Omega+3)\big)\right)=: \tilde{C}_{1}.
	\end{split}
\end{equation}
Note that $\tilde{C}_{1}$ is of order $\mathcal{O}(\delta^{-\frac{1}{2}}|\log \delta|)$.
 
Equipped with the $H^2$ estimate \eqref{hnH2} and the gradient bound \eqref{inf_hn}, we can now control the nonlinear terms by using Lemma~\ref{nonlinear es} as
\begin{equation}\label{M_1}
	\begin{split}
		\|f_{0}(h^{n})\|_2
		&\le C_\Omega\left(3\|\nabla_{N}h^{n}\|_{\infty}^{2}+1\right)\|\Delta_{N}h^{n}\|_{2}\\
		&\le C_\Omega\left(3\tilde{C}_{1}^{2}+1\right)\|\Delta_{N}h^{n}\|_{2}
		=: M_{1}\|\Delta_{N}h^{n}\|_{2},
	\end{split}
\end{equation}
and
\begin{equation}\label{dotM_1}
	\begin{split}
		\|\nabla_{N}f_{0}(h^{n})\|_2
		&\le C_\Omega\left(\|\nabla_{N}h^{n}\|_{\infty}^{2}+\|h^{n}\|_{H_N^2}\|\nabla_{N}h^{n}\|_{\infty}+1\right)\|\nabla_{N}\Delta_{N}h^{n}\|_{2}\\
		&\le C_\Omega\left(\tilde{C}_{1}^{2}+\tilde{C}_{0}\tilde{C}_{1}+1\right)\|\nabla_{N}\Delta_{N}h^{n}\|_{2}\\
		&=:\dot{M}_{1}\|\nabla_{N}\Delta_{N}h^{n}\|_{2},
	\end{split}
\end{equation}
where $M_{1}=C_\Omega\left(3\tilde{C}_{1}^{2}+1\right)$ and $\dot{M}_{1}=C_\Omega\left(\tilde{C}_{1}^{2}+\tilde{C}_{0}\tilde{C}_{1}+1\right)$
are both of order $\mathcal{O}(\delta^{-1}|\log \delta|^2)$.

\subsection{Preliminary $H^2$ and $H^3$ estimates for $\tilde{h}^{n+1}$}

In this subsection, we aim to derive rough $H^2$ and $H^3$ estimates for the intermediate stage numerical solution $\tilde{h}^{n+1}$.
The original formulation \eqref{sETDRK2_1} of the evolutionary algorithm couples the linear dissipative contribution with the nonlinear forcing term,
making it inconvenient for conducting the theoretical analysis.
To facilitate a more streamlined estimate, we introduce the auxiliary variable
\begin{equation}\label{aux-variable}
h^{n+1,*} := e^{-\tau L_{\kappa}} h^n =h^n-\tau\mathcal{A}_1L_{\kappa}h^n,
\end{equation}
where the commutativity of the operators $\mathcal{A}_1$ and $L_\kappa$ is used.
Then, the evolutionary equation \eqref{sETDRK2_1} can be rewritten as the following two-substage system:
\begin{subequations}
\begin{align}
	\frac{h^{n+1,*} - h^n}{\tau} &= - \mathcal{A}_1 L_{\kappa} h^n,\label{rewr_sETDRK2_11}\\
	\frac{\tilde{h}^{n+1} - h^{n+1,*}}{\tau} &= \mathcal{A}_1 f_{\kappa} (h^n).\label{rewr_sETDRK2_12}
\end{align}
\end{subequations}
Here the first substage corresponds to the pure linear evolution generated by the operator $L_\kappa$, while the second substage accounts for the nonlinear term.

We first conduct a discrete $H^3$ estimate for the intermediate stage solution $\tilde{h}^{n+1}$.
Taking the discrete $L^2$ inner product of \eqref{rewr_sETDRK2_11} with $ -\tau\Delta_{N}^3 (h^{n+1,*} + h^n) $ yields
\begin{equation}\label{H31es1}
	  \langle h^{n+1,*}-h^n, -\Delta_{N}^3 (h^{n+1,*}+h^n) \rangle 
	+ \tau\langle \mathcal{A}_1 L_{\kappa} h^n, -\Delta_{N}^3(h^{n+1,*}+h^n) \rangle=0.
\end{equation}
Applying the summation-by-parts formula
\begin{equation*}
\begin{aligned}
\langle h^{n+1,*}-h^n, -\Delta_{N}^3 (h^{n+1,*}+h^n) \rangle
     &  = \|\nabla_{N}\Delta_{N}h^{n+1,*}\|_{2}^{2}-\|\nabla_{N}\Delta_{N}h^{n}\|_{2}^{2}, \\
\langle \mathcal{A}_{1} L_\kappa h^n, -\Delta_{N}^3 h^n \rangle
&	= \|\mathcal{A}_{1}^{\frac12}L_\kappa^{\frac12}\nabla_N\Delta_N h^n\|_2^2,
\end{aligned}
\end{equation*}
we obtain from \eqref{H31es1} that
\begin{equation}\label{H31es3}
	 \|\nabla_{N}\Delta_{N}h^{n+1,*}\|_{2}^{2}-\|\nabla_{N}\Delta_{N}h^{n}\|_{2}^{2}
    + \tau\|\mathcal{A}_{1}^{\frac12}L_{\kappa}^{\frac12}\nabla_{N}\Delta_{N}h^n\|_2^2
    + \tau\langle \mathcal{A}_{1}L_{\kappa}h^n, -\Delta_{N}^3 h^{n+1,*} \rangle = 0.
\end{equation}
Similarly, taking the discrete $L^2$ inner product of \eqref{rewr_sETDRK2_12} with $-2\tau\Delta_{N}^3\tilde{h}^{n+1}$ results in
\begin{equation}\label{H31es4}
	  \|\nabla_{N}\Delta_{N}\tilde{h}^{n+1}\|_{2}^{2}-\|\nabla_{N}\Delta_{N}h^{n+1,*}\|_{2}^{2}
         +\|\nabla_{N}\Delta_{N}(\tilde{h}^{n+1}-h^{n+1,*})\|_{2}^{2}
	= 2\tau \langle \mathcal{A}_{1}f_{\kappa}(h^{n}), -\Delta_{N}^3\tilde{h}^{n+1}\rangle,
\end{equation}
where we used the identity
\begin{equation*}
 \langle \tilde{h}^{n+1}-h^{n+1,*},-2\Delta_{N}^3\tilde{h}^{n+1} \rangle
      =\|\nabla_{N}\Delta_{N}\tilde{h}^{n+1}\|_{2}^{2}-\|\nabla_{N}\Delta_{N}h^{n+1,*}\|_{2}^{2}
         +\|\nabla_{N}\Delta_{N}(\tilde{h}^{n+1}-h^{n+1,*})\|_{2}^{2}.
\end{equation*}
Adding \eqref{H31es3} and \eqref{H31es4} yields
\begin{equation}\label{H31es6}
	\begin{split}
		&  \|\nabla_{N}\Delta_{N}\tilde{h}^{n+1}\|_{2}^{2}-\|\nabla_{N}\Delta_{N}h^{n}\|_{2}^{2}
	     + \tau\|\mathcal{A}_{1}^{\frac12}L_{\kappa}^{\frac12}\nabla_{N}\Delta_{N}h^n\|_2^2\\
		&\qquad  + \tau\langle \mathcal{A}_{1}L_{\kappa}h^n, -\Delta_{N}^3 h^{n+1,*} \rangle
		         + \|\nabla_{N}\Delta_{N}(\tilde{h}^{n+1}-h^{n+1,*})\|_{2}^{2}
		        = 2\tau \langle \mathcal{A}_{1}f_{\kappa}(h^{n}),-\Delta_{N}^3\tilde{h}^{n+1} \rangle.
	\end{split}
\end{equation}
Applying \eqref{gn6_es_prop} in Proposition~\ref{gn56_es_prop} with $f=\nabla_{N}\Delta_{N}h^n$ and $g=\nabla_{N}\Delta_{N}\tilde{h}^{n+1}$ yields
\begin{equation*}
	 \tau \langle \mathcal{A}_{1} L_{\kappa} h^n, -\Delta_{N}^3 h^{n+1,*}\rangle 
	+ \|\nabla_{N}\Delta_{N}(\tilde{h}^{n+1} - h^{n+1,*})\|_2^2 
	\geq \tau\|\mathcal{A}_{1}^{\frac12}L_{\kappa}^{\frac12}\nabla_{N}\Delta_{N}\tilde{h}^{n+1} \|_{2}^2.
\end{equation*}
Substituting this inequality back into \eqref{H31es6}, we arrive at
\begin{equation}\label{H31es7}
	\begin{split}
	&\quad\|\nabla_{N}\Delta_{N}\tilde{h}^{n+1}\|_{2}^{2}
    + \tau\|\mathcal{A}_{1}^{\frac12}L_{\kappa}^{\frac12}\nabla_{N}\Delta_{N}h^n\|_2^2
    + \tau\|\mathcal{A}_{1}^{\frac12}L_{\kappa}^{\frac12}\nabla_{N}\Delta_{N}\tilde{h}^{n+1}\|_2^2\\
	&\le \|\nabla_{N}\Delta_{N}h^{n}\|_{2}^{2}
	+ 2\tau \langle \mathcal{A}_{1}f_{\kappa}(h^{n}),-\Delta_{N}^3\tilde{h}^{n+1} \rangle.
    \end{split}
\end{equation}
Setting $f$ in \eqref{gn6_es} as $\mathcal{A}_{1}^{\frac12}\nabla_{N}\Delta_{N}h^n$ and $\mathcal{A}_{1}^{\frac12}\nabla_{N}\Delta_{N}\tilde{h}^{n+1}$ gives, respectively,
\begin{equation}\label{H31es2}
\begin{aligned}
\|\mathcal{A}_{1}^{\frac12}L_\kappa^{\frac12}\nabla_N\Delta_N h^n\|_2^2 
& = \delta\|\mathcal{A}_{1}^{\frac12}\nabla_{N}\Delta_{N}^2 h^n\|_2^2 + \kappa\|\mathcal{A}_{1}^{\frac12}\Delta_{N}^2 h^{n}\|_2^2, \\
\|\mathcal{A}_{1}^{\frac12}L_\kappa^{\frac12}\nabla_N\Delta_N \tilde{h}^{n+1}\|_2^2 
& = \delta\|\mathcal{A}_{1}^{\frac12}\nabla_{N}\Delta_{N}^2 \tilde{h}^{n+1}\|_2^2 + \kappa\|\mathcal{A}_{1}^{\frac12}\Delta_{N}^2 \tilde{h}^{n+1}\|_2^2.
\end{aligned}
\end{equation}

The nonlinear term in \eqref{H31es7} can be decomposed into two parts:
\begin{equation*}
		2\langle \mathcal{A}_{1}f_{\kappa}(h^{n}),-\Delta_{N}^3\tilde{h}^{n+1} \rangle 
	  = 2\langle \mathcal{A}_{1} f_{0}(h^{n}), -\Delta_{N}^3\tilde{h}^{n+1} \rangle 
	    - 2\kappa \langle \mathcal{A}_{1}\Delta_{N} h^{n}, -\Delta_{N}^3\tilde{h}^{n+1} \rangle.
\end{equation*}
For the stabilized part, we have
\begin{equation}\label{gn1nabla}
		-2\kappa \langle \mathcal{A}_{1}\Delta_{N} h^{n}, -\Delta_{N}^3\tilde{h}^{n+1} \rangle
		= \kappa(\|\mathcal{A}_{1}^{\frac12}\Delta_{N}^{2} h^{n}\|_{2}^{2}
		  + \|\mathcal{A}_{1}^{\frac12}\Delta_{N}^{2}\tilde{h}^{n+1}\|_{2}^{2})
		  - \kappa\|\mathcal{A}_{1}^{\frac12}\Delta_{N}^{2}(\tilde{h}^{n+1}-h^{n})\|_{2}^{2}.
\end{equation}
The remaining part is analyzed by invoking identity \eqref{G1/2 part} and the inequalities \eqref{gn12_es},
\begin{equation}\label{gn4nablad31}
	\begin{aligned}
		 2\langle \mathcal{A}_{1} f_{0}(h^{n}), -\Delta_{N}^3\tilde{h}^{n+1} \rangle
		&\le 2\|\mathcal{A}_{1}^{\frac12}\nabla_{N}f_{0}(h^{n})\|_2 \|\mathcal{A}_{1}^{\frac12} \nabla_{N} \Delta_{N}^2 \tilde{h}^{n+1}\|_2 \\
		&\le 2\|\nabla_{N}f_{0}(h^{n})\|_2 \|\mathcal{A}_{1}^{\frac12} \nabla_{N} \Delta_{N}^2 \tilde{h}^{n+1}\|_2\\
		&\le \delta^{-1}\dot{M}_{1}^2\|\nabla_{N} \Delta_{N}h^{n}\|_2^2
		 + \delta\|\mathcal{A}_{1}^{\frac12} \nabla_{N} \Delta_{N}^2 \tilde{h}^{n+1}\|_2^2,
	\end{aligned}
\end{equation}
in which the estimate \eqref{dotM_1} has been applied at the last step.
A substitution of \eqref{H31es2}, \eqref{gn1nabla} and \eqref{gn4nablad31} into \eqref{H31es7} provides
\begin{equation}\label{H3_rough_est1}
	\begin{split}
	   \|\nabla_{N}\Delta_{N}\tilde{h}^{n+1}\|_{2}^{2}
	 + \kappa\tau\|\mathcal{A}_{1}^{\frac12}\Delta_{N}^{2}(\tilde{h}^{n+1}-h^{n})\|_{2}^{2}
	 &\le \|\nabla_{N}\Delta_{N}h^{n}\|_{2}^{2}+\tau\delta^{-1}\dot{M}_{1}^2\|\nabla_{N} \Delta_{N}h^{n}\|_2^2\\
	 &= (1+\tau\delta^{-1}\dot{M}_{1}^2)\|\nabla_{N} \Delta_{N}h^{n}\|_2^2.
	\end{split}
\end{equation}

Analogously, taking the discrete $L^2$ inner product of \eqref{rewr_sETDRK2_11} with $ \tau\Delta_{N}^2 (h^{n+1,*} + h^n) $ and of \eqref{rewr_sETDRK2_12} with $2\tau\Delta_{N}^2\tilde{h}^{n+1}$, we obtain the rough $H^2$ estimate
\begin{equation}\label{H2_rough_est1}
		\|\Delta_{N}\tilde{h}^{n+1}\|_{2}^{2}+\kappa\tau\|\mathcal{A}_{1}^{\frac12}\nabla_{N}\Delta_{N}(\tilde{h}^{n+1}-h^{n})\|_{2}^{2}
		\le (1 + \tau\delta^{-1}M_{1}^{2})\|\Delta_{N}h^{n}\|_{2}^{2}.
\end{equation}

Under the time-step constraint 
\begin{equation}\label{tau1}
	\tau \le \min \{\delta M_{1}^{-2},\ \delta\dot{M}_{1}^{-2}\},
\end{equation}
which is of order $\mathcal{O}(\delta^{3}|\log \delta|^{-4})$,
we conclude from \eqref{H3_rough_est1} and \eqref{H2_rough_est1} that
\begin{equation}\label{H2_tilh and H3_tilh}
	\|\Delta_{N}\tilde{h}^{n+1}\|_{2}^{2}\le 2\|\Delta_{N}h^{n}\|_{2}^{2},\qquad
	\|\nabla_{N}\Delta_{N}\tilde{h}^{n+1}\|_{2}^{2}\le 2\|\nabla_{N}\Delta_{N}h^{n}\|_{2}^{2},
\end{equation}
and
\begin{equation}\label{kappa tau}
	    \kappa\tau\|\mathcal{A}_{1}^{\frac12}\nabla_{N}\Delta_{N}(\tilde{h}^{n+1}-h^{n})\|_{2}^{2}
	\le 2\|\Delta_{N}h^{n}\|_{2}^{2}.
\end{equation}
By virtue of the inequality \eqref{interpolation ineq},
the discrete $L^{\infty}$ norm of $\nabla_{N}\tilde{h}^{n+1}$ can be bounded as
\begin{equation}\label{inf_tilh}
	\begin{split}
		\|\nabla_{N}\tilde{h}^{n+1}\|_\infty 	
		& \le 1 + \hat{C}_1 \|\tilde{h}^{n+1}\|_{H_N^2} \left(\log (\|\tilde{h}^{n+1}\|_{H_N^3} + 3)  + \log \hat{C}_2\right)\\
		& \le 1 + \hat{C}_1 C_\Omega \|\Delta_N \tilde{h}^{n+1}\|_2 \left(\log (C_\Omega \|\nabla_{N}\Delta_{N}\tilde{h}^{n+1}\|_2 + 3) + \log \hat{C}_2\right)\\
		& \le 1 + \sqrt{2} \hat{C}_1 C_\Omega \|\Delta_N h^n\|_2 \left(\log (\sqrt{2} C_\Omega \|\nabla_{N}\Delta_{N} h^n\|_2 + 3) + \log \hat{C}_2\right)\\
		& \le 1 + \sqrt{2} \hat{C}_1 C_\Omega \tilde{C}_{0} \left(\log (\sqrt{2} C_\Omega \delta^{-4} + 3) + \log \hat{C}_2\right)\\
		& \le 1 + \sqrt{2} \hat{C}_1 C_\Omega \tilde{C}_{0} \left(\log (\delta^{-4}) + \log (\sqrt{2} C_\Omega + 3)  + \log \hat{C}_2\right)\\
		& = 1 + \sqrt{2} \hat{C}_1 C_\Omega \tilde{C}_{0} \left(4 |\log \delta| + \log \big(\hat{C}_2(\sqrt{2} C_\Omega + 3)\big) \right) =:\tilde{C}_{2},
	\end{split}
\end{equation}
provided that $\delta$ is sufficiently small,
where $\tilde{C}_{2}$ is of order $\mathcal{O}(\delta^{-\frac{1}{2}}|\log \delta|)$, the same as $\tilde{C}_{1}$.
Equipped with the $H^2$ and $H^3$ bounds in \eqref{H2_tilh and H3_tilh}, together with the discrete $L^{\infty}$ estimate \eqref{inf_tilh},
we are in a position to control the nonlinear part in terms of $\tilde{h}^{n+1}$ as
\begin{equation}\label{M_2}
	\begin{split}
		     \|f_{0}(\tilde{h}^{n+1})\|_2
		&\le C_\Omega\left(3\|\nabla_{N}\tilde{h}^{n+1}\|_{\infty}^{2}+1\right)\|\Delta_{N}\tilde{h}^{n+1}\|_{2}\\
		&\le \sqrt{2} C_\Omega (3\tilde{C}_{2}^{2}+1) \|\Delta_{N}h^{n}\|_{2}
		=: M_{2}\|\Delta_{N}h^{n}\|_{2},
	\end{split}
\end{equation}
and
\begin{equation}\label{dotM_2}
	\begin{split}
		\|\nabla_{N}f_{0}(\tilde{h}^{n+1})\|_2
		&\le C_\Omega\left(\|\nabla_{N}\tilde{h}^{n+1}\|_{\infty}^{2}+\|\tilde{h}^{n+1}\|_{H_N^2}\|\nabla_{N}\tilde{h}^{n+1}\|_{\infty}+1\right)
		     \|\nabla_{N}\Delta_{N}\tilde{h}^{n+1}\|_{2}\\
		&\le \sqrt{2} C_\Omega (\tilde{C}_{2}^{2}+\sqrt{2}C_\Omega\tilde{C}_{0}\tilde{C}_{2}+1) \|\nabla_{N}\Delta_{N}h^{n}\|_{2}\\
		&=: \dot{M}_{2}\|\nabla_{N}\Delta_{N}h^{n}\|_{2},
	\end{split}
\end{equation}
where $M_{2} = \sqrt{2} C_\Omega (3\tilde{C}_{2}^{2}+1)$
and $\dot{M}_{2} = \sqrt{2} C_\Omega (\tilde{C}_{2}^{2}+\sqrt{2}C_\Omega\tilde{C}_{0}\tilde{C}_{2}+1)$
are both of order $\mathcal{O}(\delta^{-1}|\log \delta|^2)$.

\subsection{Preliminary $H^2$ and $H^3$ estimates for $h^{n+1}$}

\subsubsection{Rough $H^2$ estimate for $h^{n+1}$}

This subsection is devoted to a rough $H^2$ estimate for the numerical solution $h^{n+1}$ generated by the second stage of the sETDRK2 scheme.
As before, we introduce the auxiliary variable \eqref{aux-variable},
and rewrite the formula \eqref{sETDRK2_2} as the following two-substage system:
\begin{subequations}\label{rewr_sETDRK2_2}
\begin{align}
	\frac{h^{n+1,*} - h^n}{\tau} &= - \mathcal{A}_{1} L_{\kappa} h^n, \label{rewr_sETDRK2_21}\\
	\frac{h^{n+1} - h^{n+1,*}}{\tau} &= \mathcal{A}_{1} f_{\kappa}(h^n) + \mathcal{A}_{2} (f_{\kappa}(\tilde{h}^{n+1}) - f_{\kappa}(h^n)). \label{rewr_sETDRK2_22}
\end{align}
\end{subequations}

Since \eqref{rewr_sETDRK2_21} coincides with \eqref{rewr_sETDRK2_11},
testing it with $\tau\Delta_{N}^2 (h^{n+1,*} + h^n)$ in the discrete $L^2$ inner product,
by similar analysis to that for \eqref{H31es3}, yields
\begin{equation}\label{H21es3}
      \|\Delta_{N}h^{n+1,*}\|_{2}^{2}-\|\Delta_{N}h^{n}\|_{2}^{2}
	+ \tau \|\mathcal{A}_{1}^{\frac12}L_{\kappa}^{\frac12}\Delta_{N}h^n\|_2^2
	+ \tau \langle \mathcal{A}_{1}L_{\kappa}h^n, \Delta_{N}^2 h^{n+1,*} \rangle = 0.
\end{equation}
Taking the discrete $L^2$ inner product of~\eqref{rewr_sETDRK2_22} with $2\tau\Delta_{N}^2 h^{n+1}$ leads to
\begin{equation}\label{H22es1}
	  \langle h^{n+1} - h^{n+1,*}, 2\Delta_{N}^2 h^{n+1}\rangle 
	= 2\tau\langle \mathcal{A}_{1} f_{\kappa}(h^n), \Delta_{N}^2 h^{n+1}\rangle 
	+ 2\tau\langle \mathcal{A}_{2} (f_{\kappa}(\tilde{h}^{n+1})-f_{\kappa}(h^n)), \Delta_{N}^2 h^{n+1}\rangle.
\end{equation}
Adding \eqref{H21es3} and \eqref{H22es1}, and applying the following identity and equality
\begin{align*}
	&\langle h^{n+1} - h^{n+1,*}, 2\Delta_{N}^2 h^{n+1} \rangle 
	= \|\Delta_{N} h^{n+1}\|_2^2 - \|\Delta_{N} h^{n+1,*}\|_2^2 + \|\Delta_{N}(h^{n+1} - h^{n+1,*})\|_2^2,\\
	&\tau\langle \mathcal{A}_{1} L_{\kappa} h^n, \Delta_{N}^2 h^{n+1,*} \rangle + \|\Delta_{N}(h^{n+1} - h^{n+1,*})\|_2^2 
	\geq \tau\|\mathcal{A}_{1}^{\frac12}L_{\kappa}^{\frac12}\Delta_{N} h^{n+1}\|_2^2,
\end{align*}
we can obtain
\begin{equation}\label{H22es2}
	\begin{split}
		&\quad\|\Delta_{N} h^{n+1}\|_2^2 - \|\Delta_{N} h^n\|_2^2 
		+ \tau\|\mathcal{A}_{1}^{\frac12}L_{\kappa}^{\frac12}\Delta_{N} h^n\|_2^2 
		+ \tau\|\mathcal{A}_{1}^{\frac12}L_{\kappa}^{\frac12}\Delta_{N} h^{n+1}\|_2^2 \\
		&\le 2\tau\langle \mathcal{A}_{1} f_{\kappa}(h^n), \Delta_{N}^2 h^{n+1} \rangle
		   + 2\tau\langle \mathcal{A}_{2}(f_{\kappa}(\tilde{h}^{n+1}) - f_{\kappa}(h^n)), \Delta_{N}^2 h^{n+1} \rangle.
	\end{split} 
\end{equation}
Setting $f$ in \eqref{gn6_es} as $\mathcal{A}_{1}^{\frac12}\Delta_{N}h^n$ and $\mathcal{A}_{1}^{\frac12}\Delta_{N}h^{n+1}$ gives, respectively,
\begin{equation}\label{H22es2b}
\begin{aligned}
\|\mathcal{A}_{1}^{\frac12}L_\kappa^{\frac12}\Delta_N h^n\|_2^2 
& = \delta\|\mathcal{A}_{1}^{\frac12}\Delta_{N}^2 h^n\|_2^2 + \kappa\|\mathcal{A}_{1}^{\frac12}\nabla_N\Delta_{N} h^{n}\|_2^2, \\
\|\mathcal{A}_{1}^{\frac12}L_\kappa^{\frac12}\Delta_N h^{n+1}\|_2^2 
& = \delta\|\mathcal{A}_{1}^{\frac12}\Delta_{N}^2 h^{n+1}\|_2^2 + \kappa\|\mathcal{A}_{1}^{\frac12}\nabla_N\Delta_{N} h^{n+1}\|_2^2.
\end{aligned}
\end{equation}

For the first term on the right-hand side of \eqref{H22es2}, we decompose it into
\begin{equation*}
		  2\langle \mathcal{A}_{1}f_{\kappa}(h^{n}),\Delta_{N}^2 h^{n+1 }\rangle 
		= 2\langle \mathcal{A}_{1} f_{0}(h^{n}), \Delta_{N}^2 h^{n+1} \rangle 
		 - 2\kappa \langle \mathcal{A}_{1}\Delta_{N} h^{n}, \Delta_{N}^2 h^{n+1} \rangle.
\end{equation*}
Regarding the nonlinear component, using \eqref{G1/2 part}, \eqref{gn12_es}, and \eqref{M_1}, we deduce
\begin{equation}\label{H22es4}
	\begin{aligned}
	         2\langle \mathcal{A}_{1} f_{0}(h^{n}), \Delta_{N}^2 h^{n+1} \rangle
		&\le 2\|\mathcal{A}_{1}^{\frac12}f_{0}(h^{n})\|_2 \|\mathcal{A}_{1}^{\frac12}\Delta_{N}^2 h^{n+1}\|_2 \\
		&\le 2\|f_{0}(h^{n})\|_2 \|\mathcal{A}_{1}^{\frac12}\Delta_{N}^2 h^{n+1}\|_2 \\
		&\le \frac{3}{\delta}M_{1}^2\|\Delta_{N}h^{n}\|_{2}^2 + \frac{\delta}{3}\|\mathcal{A}_{1}^{\frac12}\Delta_{N}^2 h^{n+1}\|_2^2.
	\end{aligned}
\end{equation}
For the stabilization term, summation by parts imply
\begin{equation}\label{H22es5}
	\begin{split}
		-2\kappa \langle \mathcal{A}_{1}\Delta_{N} h^{n}, \Delta_{N}^2 h^{n+1} \rangle
		= \kappa(\|\mathcal{A}_{1}^{\frac12}\nabla_{N}\Delta_{N} h^{n}\|_{2}^{2}
		 + \|\mathcal{A}_{1}^{\frac12}\nabla_{N}\Delta_{N}h^{n+1}\|_{2}^{2})
		 - \kappa\|\mathcal{A}_{1}^{\frac12}\nabla_{N}\Delta_{N}(h^{n+1}-h^{n})\|_{2}^{2}.
	\end{split}
\end{equation}
The second term on the right-hand side of \eqref{H22es2} can be decomposed in the similar way as
\begin{equation}\label{second_rhs_split}
	\begin{split}
		&\quad 2\langle \mathcal{A}_{2} (f_{\kappa}(\tilde{h}^{n+1})-f_{\kappa}(h^n)), \Delta_{N}^2 h^{n+1}\rangle\\
		&= 2\langle \mathcal{A}_{2}(f_{0}(\tilde{h}^{n+1})-f_{0}(h^{n})),\Delta_{N}^2 h^{n+1}\rangle
		  -2\kappa\langle \mathcal{A}_{2}\Delta_{N}(\tilde{h}^{n+1}-h^n),\Delta_{N}^2 h^{n+1}\rangle.
	\end{split}
\end{equation}
Applying \eqref{G134}, \eqref{gn12_es}, and \eqref{M_2}, the first part is bounded by
\begin{equation}\label{H22es6}
	\begin{split}
	         2\langle \mathcal{A}_{2}f_{0}(\tilde{h}^{n+1}),\Delta_{N}^2 h^{n+1} \rangle
		&\le 2\|\mathcal{A}_{1}^{-\frac12}\mathcal{A}_{2}f_{0}(\tilde{h}^{n+1})\|_{2}\|\mathcal{A}_{1}^{\frac12}\Delta_{N}^2 h^{n+1}\|_{2}\\
		&\le \sqrt{2}\|f_{0}(\tilde{h}^{n+1})\|_{2}\|\mathcal{A}_{1}^{\frac12}\Delta_{N}^2 h^{n+1}\|_{2}\\
		&\le \frac{3}{2\delta}M_{2}^2\|\Delta_{N}h^{n}\|_{2}^2 + \frac{\delta}{3}\|\mathcal{A}_{1}^{\frac12}\Delta_{N}^2 h^{n+1}\|_{2}^2.
	\end{split}
\end{equation}
Similarly, the other nonlinear term satisfies
\begin{equation}\label{H22es7}
	\begin{split}
		    -2\langle \mathcal{A}_{2}f_{0}(h^{n}),\Delta_{N}^2 h^{n+1} \rangle
		&\le \frac{3}{2\delta}M_{1}^2\|\Delta_{N}h^{n}\|_{2}^2 
		     + \frac{\delta}{3}\|\mathcal{A}_{1}^{\frac12}\Delta_{N}^2 h^{n+1}\|_{2}^2.
	\end{split}
\end{equation}
For the stabilization term in \eqref{second_rhs_split}, we begin with the following estimation:
\begin{equation*}
	\begin{split}
		-2\kappa\langle \mathcal{A}_{2}\Delta_{N}(\tilde{h}^{n+1}-h^n),\Delta_{N}^2 h^{n+1} \rangle
		&\le 2\kappa \|\mathcal{A}_{2}^{\frac12}\nabla_{N}\Delta_{N}(\tilde{h}^{n+1}-h^n)\|_{2}\|\mathcal{A}_{2}^{\frac12}\nabla_{N}\Delta_{N} h^{n+1}\|_{2}\\
		&\le 2\kappa \|\mathcal{A}_{1}^{\frac12}\nabla_{N}\Delta_{N}(\tilde{h}^{n+1}-h^n)\|_{2}^{2}
		     + \frac{\kappa}{2}\|\mathcal{A}_{1}^{\frac12}\nabla_{N}\Delta_{N} h^{n+1}\|_{2}^{2},
	\end{split}
\end{equation*}
where inequalities in \eqref{gn12_es} have been used at the last step.
By the triangle inequality, the second term on the right-hand side satisfies
\begin{equation*}
	\begin{split}
		\frac{\kappa}{2}\|\mathcal{A}_{1}^{\frac12}\nabla_{N}\Delta_{N} h^{n+1}\|_{2}^{2} 
&	\le \kappa\|\mathcal{A}_{1}^{\frac12}\nabla_{N}\Delta_{N} (h^{n+1}-h^n)\|_{2}^{2}
	   + \kappa\|\mathcal{A}_{1}^{\frac12}\nabla_{N}\Delta_{N} h^n\|_{2}^{2} \\
&   \le \kappa\|\mathcal{A}_{1}^{\frac12}\nabla_{N}\Delta_{N} (h^{n+1}-h^n)\|_{2}^{2}
	   + \frac{\kappa^2}{4\delta}\|\Delta_{N}h^{n}\|_{2}^2 
		     + \delta\|\mathcal{A}_{1}^{\frac12}\Delta_{N}^2 h^n\|_{2}^{2}.
	\end{split}
\end{equation*}
Then, we obtain the upper bound for the stabilization term as
\begin{equation}\label{H22es8}
	\begin{split}
		-2\kappa\langle \mathcal{A}_{2}\Delta_{N}(\tilde{h}^{n+1}-h^n),\Delta_{N}^2 h^{n+1} \rangle
		&\le 2\kappa\|\mathcal{A}_{1}^{\frac12}\nabla_{N}\Delta_{N} (\tilde{h}^{n+1}-h^n)\|_{2}^{2}
		    + \kappa\|\mathcal{A}_{1}^{\frac12}\nabla_{N}\Delta_{N} (h^{n+1}-h^n)\|_{2}^{2}\\
		&\quad +\frac{\kappa^2}{4\delta}\|\Delta_{N}h^{n}\|_{2}^2 
		     + \delta\|\mathcal{A}_{1}^{\frac12}\Delta_{N}^2 h^n\|_{2}^{2}.
	\end{split}
\end{equation}
Substituting \eqref{H22es4}--\eqref{H22es8} back into \eqref{H22es2} and using \eqref{H22es2b} and \eqref{kappa tau}, we arrive at
\begin{equation*}
	\begin{split}
		\|\Delta_{N} h^{n+1}\|_2^2 
  & \le \|\Delta_{N}h^{n}\|_{2}^2 + \frac{\tau}{4\delta}(18M_{1}^2+6M_{2}^2+\kappa^2) \|\Delta_{N}h^{n}\|_{2}^2
  + 2\kappa \tau\|\mathcal{A}_{1}^{\frac12}\nabla_{N}\Delta_{N} (\tilde{h}^{n+1}-h^n)\|_{2}^{2} \\
		&\le \Big(5+\frac{\tau}{4\delta}(18M_{1}^2+6M_{2}^2+\kappa^2)\Big) \|\Delta_{N}h^{n}\|_{2}^2.
	\end{split}
\end{equation*}
Consequently, under the time-step constraint
\begin{equation}\label{tau2}
	\tau \le 4\delta (18M_{1}^2+6M_{2}^2+\kappa^2)^{-1},
\end{equation}
we obtain the rough $H^2$ estimate for $h^{n+1}$ as
\begin{equation}\label{H2_hn1}
\|\Delta_N h^{n+1}\|_2^2 \le 6\|\Delta_{N}h^{n}\|_{2}^2.
\end{equation}

\subsubsection{Uniform-in-time $H^3$ estimate for $h^{n+1}$}

Since the reformulation \eqref{rewr_sETDRK2_2} is impractical for the weighed Sobolev interpolation analysis,
we apply the inverse operator $\mathcal{A}_{1}^{-1}$ to \eqref{rewr_sETDRK2_2} to obtain
\begin{subequations}
\begin{align}
	   \frac{\mathcal{A}_{1}^{-1}(h^{n+1,*} - h^n)}{\tau} 
	&= -L_{\kappa}h^n, \label{rerewr_sETDRK2_21}\\
	   \frac{\mathcal{A}_{1}^{-1}(h^{n+1} - h^{n+1,*})}{\tau} 
	&= f_{\kappa}(h^n) + \mathcal{A}_{1}^{-1}\mathcal{A}_{2}(f_{\kappa}(\tilde{h}^{n+1}) - f_{\kappa}(h^n)). \label{rerewr_sETDRK2_22}
\end{align}
\end{subequations}
Taking the discrete $L^2$ inner product of \eqref{rerewr_sETDRK2_21} with $ -\tau\Delta_{N}^3 (h^{n+1,*} + h^n)$
and using
\[
\langle L_\kappa h^n, -\Delta_{N}^3 h^n \rangle = \|L_\kappa^{\frac12}\nabla_{N}\Delta_{N}h^n\|_2^2
\]
result in
\begin{equation}\label{H321es3}
      \|\mathcal{A}_{1}^{-\frac12}\nabla_{N}\Delta_{N}h^{n+1,*}\|_{2}^{2}
    - \|\mathcal{A}_{1}^{-\frac12}\nabla_{N}\Delta_{N}h^{n}\|_{2}^{2}
	+ \tau\|L_{\kappa}^{\frac12}\nabla_{N}\Delta_{N}h^n\|_2^2+ \tau\langle L_{\kappa}h^n, -\Delta_{N}^3 h^{n+1,*} \rangle = 0.
\end{equation}
Taking the discrete $L^2$ inner product of~\eqref{rerewr_sETDRK2_22} with $-2\tau\Delta_{N}^3 h^{n+1}$ gives
\begin{equation}\label{H32es1}
	\begin{split}
		&\quad\|\mathcal{A}_{1}^{-\frac12}\nabla_{N}\Delta_{N} h^{n+1}\|_2^2 - \|\mathcal{A}_{1}^{-\frac12}\nabla_{N}\Delta_{N} h^{n+1,*}\|_2^2 
		+ \|\mathcal{A}_{1}^{-\frac12}\nabla_{N}\Delta_{N}(h^{n+1} - h^{n+1,*})\|_2^2\\
		&= \tau\langle f_{\kappa}(h^n), -2\Delta_{N}^3 h^{n+1}\rangle 
		+ \tau\langle \mathcal{A}_{1}^{-1}\mathcal{A}_{2} (f_{\kappa}(\tilde{h}^{n+1})-f_{\kappa}(h^n)), -2\Delta_{N}^3 h^{n+1}\rangle.
	\end{split}
\end{equation}
Adding \eqref{H321es3} and \eqref{H32es1}, using the inequality
\begin{equation*}
    \tau\langle L_{\kappa} h^n, -\Delta_{N}^3 h^{n+1,*}\rangle 
    + \|\mathcal{A}_{1}^{-\frac12}\nabla_{N}\Delta_{N}(h^{n+1} - h^{n+1,*})\|_2^2 
    \ge \tau\|L_{\kappa}^{\frac12}\nabla_{N}\Delta_{N} h^{n+1}\|_2^2,
\end{equation*}
which comes from \eqref{gn6_es_prop} with $f=\mathcal{A}_{1}^{-\frac12}\nabla_{N}\Delta_{N}h^n$ and $g=\mathcal{A}_{1}^{-\frac12}\nabla_{N}\Delta_{N}h^{n+1}$,
and using \eqref{gn6_es}, we can obtain
\begin{equation}\label{H32es2}
	\begin{split}
		&\quad\|\mathcal{A}_{1}^{-\frac12}\nabla_{N}\Delta_{N} h^{n+1}\|_2^2 
		  - \|\mathcal{A}_{1}^{-\frac12}\nabla_{N}\Delta_{N} h^n\|_2^2 \\
		&\quad   + \delta \tau\|\nabla_{N}\Delta_{N}^2 h^n\|_2^2  + \delta \tau\|\nabla_{N}\Delta_{N}^2 h^{n+1}\|_2^2
                + \kappa \tau  \|\Delta_{N}^2 h^{n}\|_2^2 + \kappa \tau  \|\Delta_{N}^2 h^{n+1}\|_2^2 \\
		&\le\tau\langle f_{\kappa}(h^n), -2\Delta_{N}^3 h^{n+1}\rangle 
		  + \tau\langle \mathcal{A}_{1}^{-1}\mathcal{A}_{2} (f_{\kappa}(\tilde{h}^{n+1})-f_{\kappa}(h^n)), -2\Delta_{N}^3 h^{n+1} \rangle.
	\end{split} 
\end{equation}

Then, we proceed to estimate the nonlinear parts. Observe that
\begin{equation*}
		\langle f_{\kappa}(h^{n}),-2\Delta_{N}^3 h^{n+1} \rangle 
		= - 2\langle  f_{0}(h^{n}), \Delta_{N}^3 h^{n+1} \rangle 
		  + 2\kappa \langle \Delta_{N} h^{n}, \Delta_{N}^3 h^{n+1} \rangle.
\end{equation*}
For the nonlinear term associated with $f_0$, summation-by-parts together with \eqref{dotM_1} implies
\begin{equation}\label{H32es4}
	\begin{aligned}
	         -2\langle f_{0}(h^{n}), \Delta_{N}^3 h^{n+1} \rangle
		&\le 2\|\nabla_{N}f_{0}(h^{n})\|_2 \|\nabla_{N}\Delta_{N}^2 h^{n+1}\|_2 \\
		&\le \frac{2}{\delta}\dot{M}_{1}^2\|\nabla_{N}\Delta_{N} h^{n}\|_2^2 
		      + \frac{\delta}{2}\|\nabla_{N}\Delta_{N}^2 h^{n+1}\|_2^2.
	\end{aligned}
\end{equation}
Regarding the stabilization term, the Cauchy's inequality yields
\begin{equation}\label{H32es5}
	   2\kappa \langle \Delta_{N} h^{n}, \Delta_{N}^3 h^{n+1} \rangle
	\le \kappa\|\Delta_{N}^2 h^{n}\|_{2}^{2} + \kappa\|\Delta_{N}^2 h^{n+1}\|_{2}^{2}.
\end{equation}
It remains to control the nonlinear difference term. We decompose it as
\begin{equation*}
	\begin{split}
		&\quad \langle \mathcal{A}_{1}^{-1}\mathcal{A}_{2} (f_{\kappa}(\tilde{h}^{n+1})-f_{\kappa}(h^n)), -2\Delta_{N}^3 h^{n+1} \rangle\\
		&= 2\langle \mathcal{A}_{1}^{-1}\mathcal{A}_{2}(f_{0}(\tilde{h}^{n+1})-f_{0}(h^{n})), -\Delta_{N}^3 h^{n+1} \rangle
		 + 2\kappa\langle \mathcal{A}_{1}^{-1}\mathcal{A}_{2}\Delta_{N}(\tilde{h}^{n+1}-h^n), \Delta_{N}^3 h^{n+1} \rangle.
	\end{split}
\end{equation*}
Invoking \eqref{gn12_es} together with \eqref{dotM_2}, we estimate the term associated with $f_0(\tilde h^{n+1})$ as
\begin{equation}\label{H32es6}
	\begin{split}
	       	 2\langle \mathcal{A}_{1}^{-1}\mathcal{A}_{2}f_{0}(\tilde{h}^{n+1}),-\Delta_{N}^3 h^{n+1} \rangle
		&\le 2\|\nabla_{N}f_{0}(\tilde{h}^{n+1})\|_{2}\|\nabla_{N}\Delta_{N}^2 h^{n+1}\|_{2}\\
		&\le \frac{6}{\delta}\dot{M}_{2}^2\|\nabla_{N}\Delta_{N} h^{n}\|_{2}^2 
		     + \frac{\delta}{6}\|\nabla_{N}\Delta_{N}^2 h^{n+1}\|_{2}^2.
	\end{split}
\end{equation}
Analogously, an application of \eqref{dotM_1} generates
\begin{equation}\label{H32es7}
	\begin{split}
		    -2\langle \mathcal{A}_{1}^{-1}\mathcal{A}_{2}f_{0}(h^{n}),-\Delta_{N}^3 h^{n+1}\rangle
		&\le 2\|\nabla_{N}f_{0}(h^{n})\|_{2}\|\nabla_{N}\Delta_{N}^2 h^{n+1}\|_{2}\\
		&\le \frac{6}{\delta}\dot{M}_{1}^2\|\nabla_{N}\Delta_{N} h^{n}\|_{2}^2 
		     + \frac{\delta}{6}\|\nabla_{N}\Delta_{N}^2 h^{n+1}\|_{2}^2.
	\end{split}
\end{equation}
For the stabilization term, we deduce that
\begin{equation}\label{H32es8}
	\begin{split}
		&\quad 2\kappa\langle \mathcal{A}_{1}^{-1}\mathcal{A}_{2}\Delta_{N}(\tilde{h}^{n+1}-h^n),\Delta_{N}^3 h^{n+1}\rangle\\
		&\le 2\kappa \|\nabla_{N}\Delta_{N}(\tilde{h}^{n+1}-h^n)\|_{2}\|\nabla_{N}\Delta_{N}^2 h^{n+1}\|_{2}\\
		&\le 2\kappa (\|\nabla_{N}\Delta_{N}\tilde{h}^{n+1}\|_{2}+\|\nabla_{N}\Delta_{N}h^{n}\|_{2})\|\nabla_{N}\Delta_{N}^2 h^{n+1}\|_{2}\\ 
		&\le 2\kappa (\sqrt{2}+1)\|\nabla_{N}\Delta_{N}h^{n}\|_{2}\|\nabla_{N}\Delta_{N}^2 h^{n+1}\|_{2}\\
		&\le \frac{36}{\delta}\kappa^2\|\nabla_{N}\Delta_{N}h^{n}\|_{2}^2+\frac{\delta}{6}\|\nabla_{N}\Delta_{N}^2 h^{n+1}\|_{2}^2,
	\end{split}
\end{equation}
where the rough $H^3$ estimate for $\tilde{h}^{n+1}$ established in \eqref{H2_tilh and H3_tilh} has been utilized.

Substitute \eqref{H32es4}--\eqref{H32es8} into \eqref{H32es2}, we have
\begin{equation}\label{H32es9}
\|\mathcal{A}_{1}^{-\frac12}\nabla_{N}\Delta_{N} h^{n+1}\|_2^2 
		   - \|\mathcal{A}_{1}^{-\frac12}\nabla_{N}\Delta_{N} h^n\|_2^2 
		   + \delta \tau\|\nabla_{N}\Delta_{N}^2 h^n\|_2^2
		\le \tau B_{1}\|\nabla_{N}\Delta_{N} h^{n}\|_{2}^2,
\end{equation}
where $B_{1} = 2\delta^{-1}(4\dot{M}_{1}^2+3\dot{M}_{2}^2+18\kappa^2)$. Weighted Sobolev inequality \eqref{weig sob} gives
\begin{equation}\label{H32es10}
	\begin{split}
		     B_{1}\|\nabla_{N}\Delta_{N} h^{n}\|_{2}^2
		&\le B_{1}\|\Delta_{N} h^{n}\|_{2}^{\frac{4}{3}}\|\nabla_{N}\Delta_{N}^2 h^{n}\|_{2}^{\frac{2}{3}}\\
		&\le \sqrt{\frac{8}{27}}\delta^{-\frac{1}{2}}B_{1}^{\frac{3}{2}}\|\Delta_{N} h^{n}\|_{2}^2
		    + \frac{\delta}{2}\|\nabla_{N}\Delta_{N}^2 h^{n}\|_{2}^2\\
		&\le B +\frac{\delta}{2}\|\nabla_{N}\Delta_{N}^2 h^{n}\|_{2}^2,
	\end{split}
\end{equation}
in which $B=\sqrt{\frac{32}{27}}E_{0}B_{1}^{\frac{3}{2}}\delta^{-\frac{3}{2}}$, and Young's inequality has been applied in the second step.
Inserting \eqref{H32es10} into \eqref{H32es9}, we arrive at
\begin{equation*}
	\begin{split}
		 \|\mathcal{A}_{1}^{-\frac12}\nabla_{N}\Delta_{N} h^{n+1}\|_2^2 
		    + \frac{\tau\delta}{2} \|\nabla_{N}\Delta_{N}^2 h^n\|_2^2
		\le \|\mathcal{A}_{1}^{-\frac12}\nabla_{N}\Delta_{N} h^{n}\|_2^2 + \tau B.
	\end{split}
\end{equation*}
By virtue of Proposition~\ref{extra_es_G}, which states that
\begin{equation*}
	    \|\nabla_{N}\Delta_{N}^2 h^n\|_2^2
	\ge C_{\Omega}\|\mathcal{A}_{1}^{-\frac12}\nabla_{N}\Delta_{N} h^n\|_2^2,
\end{equation*}
a refined estimate can be derived as follows:
\begin{equation*}
	  \|\mathcal{A}_{1}^{-\frac12}\nabla_{N}\Delta_{N} h^{n+1}\|_2^2 
	\le \Big(1 - \frac{\tau\delta C_{\Omega}}{2}\Big) \|\mathcal{A}_{1}^{-\frac12}\nabla_{N}\Delta_{N} h^{n}\|_2^2 + \tau B.
\end{equation*}
Subsequently, a standard recursive argument implies that
\begin{equation*}
		    \|\mathcal{A}_{1}^{-\frac12}\nabla_{N}\Delta_{N} h^{n+1}\|_2^2 
		\le \Big(1 - \frac{\tau\delta C_{\Omega}}{2}\Big)^{n+1}\|\mathcal{A}_{1}^{-\frac12}\nabla_{N}\Delta_{N} h^{0}\|_2^2 
		+ \frac{2B}{\delta C_{\Omega}} \Big[1- \Big(1-\frac{\tau\delta C_{\Omega}}{2}\Big)^{n+1}\Big].
\end{equation*}
Of course, given the time step-size constraint
\begin{equation}\label{tau3}
	\tau < \frac{2}{\delta C_{\Omega}},
\end{equation}
we can introduce a global-in-time quantity $B^*$ by
\begin{equation*}
	(B^{*})^2 = \|\mathcal{A}_{1}^{-\frac12}\nabla_{N}\Delta_{N} h^{0}\|_2^2 + \frac{2B}{\delta C_{\Omega}},
\end{equation*}
which depends only on $\Omega$, $\delta$, $\kappa$ and the initial data $h^{0}$. 

Applying the inequality \eqref{gn12_es} then provides the uniform $H^3$ bound for the numerical solution:
\begin{equation}\label{uniform H3 bound}
	    \|\nabla_{N}\Delta_{N} h^{n+1}\|_2 
	\le \|\mathcal{A}_{1}^{-\frac12}\nabla_{N}\Delta_{N} h^{n+1}\|_2 
	\le B^{*}.
\end{equation}
Furthermore, a careful inspection of the preceding constants clarifies its explicit dependence on $\delta$:
\begin{equation*}
	B^{*} = \mathcal{O}(\delta^{-3}|\log \delta|^3) \le \delta^{-4},
\end{equation*}
for sufficiently small $\delta$.
This immediately validates the \textit{a priori} assumption \eqref{hnH3} at the next time step.

By the log-interpolation-embedding inequality \eqref{interpolation ineq},
we finally derive the discrete gradient estimate for $h^{n+1}$ in a similar way to \eqref{inf_tilh} for $\tilde{h}^{n+1}$,
provided that $\delta$ is sufficiently small,
\begin{equation}\label{inf_hn1}
	\begin{split}
		\|\nabla_{N}h^{n+1}\|_\infty 	
		& \le 1 + \hat{C}_1 \|h^{n+1}\|_{H_N^2} \left(\log (\|h^{n+1}\|_{H_N^3} + 3)  + \log \hat{C}_2\right)\\
		& \le 1 + \sqrt{6} \hat{C}_1 C_\Omega \|\Delta_N h^n\|_2 \left(\log (C_\Omega \|\nabla_{N}\Delta_{N} h^{n+1}\|_2 + 3) + \log \hat{C}_2\right)\\
		& \le 1 + \sqrt{6} \hat{C}_1 C_\Omega \tilde{C}_{0} \left(4 |\log \delta| + \log \big(\hat{C}_2(C_\Omega + 3)\big) \right) =:\tilde{C}_{3},
	\end{split}
\end{equation}
where $\tilde{C}_{3}$ shares the same order $\mathcal{O}(\delta^{-\frac{1}{2}}|\log \delta|)$ as $\tilde{C}_{1}$ and $\tilde{C}_{2}$.

\subsection{Justification of the \textit{a priori} assumptions and refined bounds}

A comparison among the discrete $L^\infty$ bounds for the discrete gradients of $h^n$, $\tilde{h}^{n+1}$, and $h^{n+1}$
provided in \eqref{inf_hn}, \eqref{inf_tilh}, and \eqref{inf_hn1}, respectively,
indicates that $\tilde{C}_{3} > \tilde{C}_{2} > \tilde{C}_{1}$.
Consequently, the stabilization parameter $\kappa$ for the energy stability can be directly determined via
\begin{equation}\label{final kappa}
	\kappa \ge 3\tilde{C}_{3}^2 - \frac{1}{2}.
\end{equation}
With this fixed choice of $\kappa$, we may select the time step size $\tau$ such that it satisfies \eqref{tau1}, \eqref{tau2}, \eqref{tau3},
alongside the condition specified in Proposition~\ref{extra_es_G}.
These constraints for $\tau$ imply the dependence in $\delta$ is of order $\mathcal{O}(\delta^{3}|\log \delta|^{-4})$.
Under these constraints, Theorem~\ref{energy decay theorem} guarantees that the sETDRK2 scheme \eqref{sETDRK2} satisfies the discrete energy stability at $t^{n+1}$:
\begin{equation}\label{final ener stability}
	E_{N}(h^{n+1}) \le E_N(h^n) \le E_N(h^0) = E_0.
\end{equation}
This in turn recovers the \textit{a priori} assumption \eqref{ener decay assum} at the next time step, thereby allowing a standard induction argument to proceed. 

We are now in a position to state the main theoretical result of this work.

\begin{theorem}
Assume that the initial data possesses the regularity $H^4(\Omega)$.
Let the stabilization parameter $\kappa$ be chosen as in \eqref{final kappa},
which depends exclusively on the initial energy, the domain $\Omega$, and the physical parameter $\delta$.
Furthermore, suppose that the time step size $\tau$ satisfies constraints \eqref{tau1}, \eqref{tau2}, \eqref{tau3},
as well as the condition specified in Proposition~\ref{extra_es_G}.
Then the numerical solution $\{h^n\}_{n \ge 0}$ generated by the sETDRK2 scheme \eqref{sETDRK2}
satisfies the original energy dissipation property $E_{N}(h^{n+1}) \le E_N(h^n)$ for all $n \ge 0$.
\end{theorem}

It is observed that the $H^2$ estimate \eqref{H2_hn1} and the maximum gradient norm estimate \eqref{inf_hn1} for the numerical solution $h^{n+1}$,
are established via direct analysis of the semi-implicit numerical scheme \eqref{sETDRK2}, heavily relying on the discrete Sobolev embedding inequalities.
However, the bound \eqref{H2_hn1} for $\|\Delta_{N}h^{n+1}\|_2$ explicitly depends on the corresponding bound for $\|\Delta_{N}h^{n}\|_2$,
which is not suitable for a closing induction argument.
These preliminary bounds are so rough that fail to incorporate the intrinsic variational energy structure of the epitaxial growth model into the analysis.

Indeed, to establish the energy dissipation property at the theoretical level,
a uniform gradient bond for the numerical solution is necessary to handle the nonlinear terms.
At this stage, such an estimate can only be achieved through direct $H^2$ and $H^3$ analysis.
Nevertheless, the preliminary rough estimate is sufficient to justify the stabilization parameter $\kappa$ in \eqref{final kappa},
ensuring the energy stability \eqref{final ener stability} at the next time step.
Once the energy stability is theoretically justified, substantially sharper estimates for both $\|h^{n+1}\|_{H_N^2}$ and $\|\nabla_{N} h^{n+1}\|_{\infty}$ become attainable. More specifically, we replicate the analytical procedure in \eqref{hnH2} to yield
\begin{equation*}
	\|h^{n+1}\|_{H_N^2}\le C_\Omega\|\Delta_{N}h^{n+1}\|_{2}\le C_\Omega\sqrt{\frac{2E_{0}}{\delta}}=\tilde{C}_{0}.
\end{equation*}
This bound is evidently much sharper than that obtained in \eqref{H2_hn1}.
In turn, by virtue of the log-interpolation-embedding inequality \eqref{interpolation ineq} and the uniform $H^3$ bound in \eqref{uniform H3 bound},
a refined maximum norm estimate for $\nabla_{N}h^{n+1}$ can be deduced in the same procedure as \eqref{inf_hn}, i.e.,
\[
\|\nabla_{N}h^{n+1}\|_\infty \le \tilde{C}_{1}.
\]
We emphasize that both $\tilde{C}_0$ and $\tilde{C}_1$ are global-in-time quantities.

\section{Numerical experiments}

In this section, we present a series of numerical experiments to validate the theoretical properties of the sETDRK2 scheme \eqref{sETDRK2}.
Specifically, both temporal and spatial convergence rates are examined,
followed by long-time simulations to demonstrate the energy stability, the mass conservation and power law scaling behavior of the solution.

An appropriate choice of the stabilization parameter $\kappa$ may be guided by the condition \eqref{final kappa}.
However, the concrete value of $\tilde{C}_3$ is usually not easy to determine,
and a larger stabilization parameter may lead to more computational errors.
Actually, the essential requirement of $\kappa$ has been declared by \eqref{kappa conditon} in Theorem \ref{energy decay theorem},
where $M_0$ is related to the discrete gradients of the numerical solutions at some consecutive steps.
Since the model \eqref{ss gradient} automatically ``selects'' the solution with the $1$-slope configuration,
it is reasonable to treat $M_0$ as a number close to $1$.
Therefore, throughout all numerical tests below, we fix $\kappa = 2.5$ to ensure the energy stability
without sacrificing the computational accuracy.

\subsection{Convergence tests}

We consider the spatial and temporal convergence of the proposed sETDRK2 scheme \eqref{sETDRK2} governed by \eqref{ss gradient} on the domain $\Omega = (0, 2\pi)^2$ with interface width parameters $\delta = 0.1,\, 0.01,\, 0.001$. The initial condition is given by 
\begin{equation*}
	h_0(x, y) = 0.1(\sin 3x \sin 2y + \sin 5x \sin 5y).
\end{equation*}

\begin{figure}[h!]
	\centering
    \includegraphics[width=0.6\textwidth]{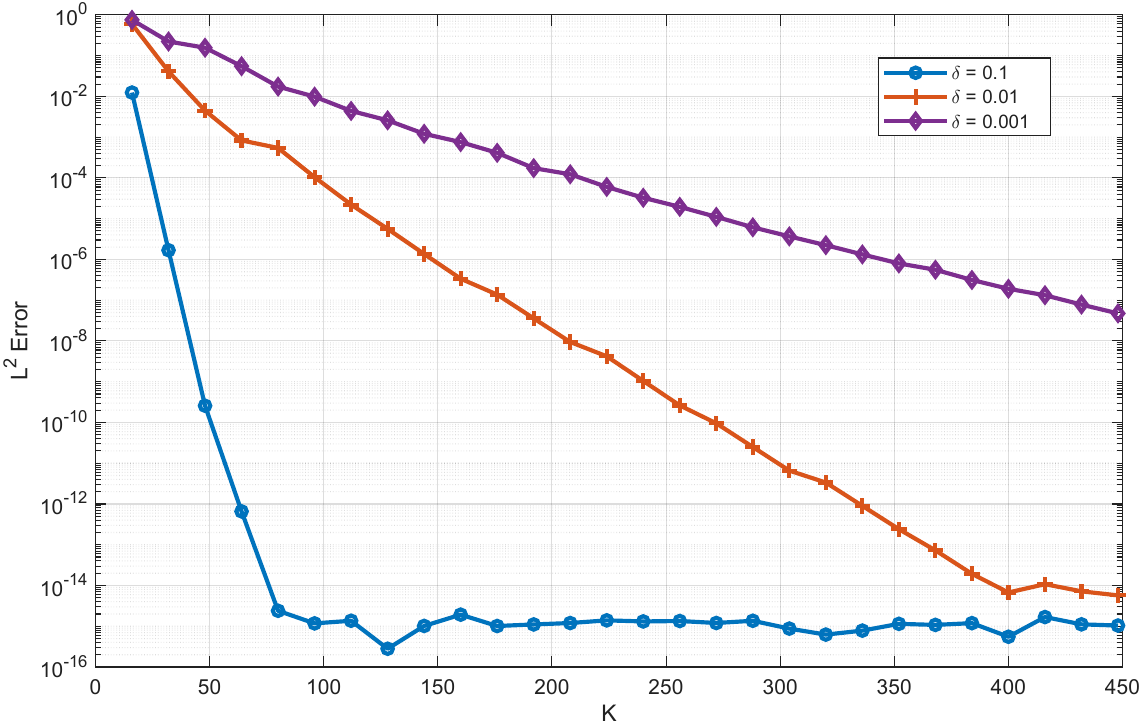}
	\caption{Spatial spectral accuracy for different $\delta$ values at $T = 1$.}
	\label{space_conver}
\end{figure}

First, we examine the spatial spectral accuracy up to the final time $T = 1$.
The time step is fixed at a small value $\tau = 0.05$.
We adopt the numerical solution computed on a highly refined mesh with $K = 2N = 2048$ as the reference benchmark,
whose trigonometric interpolant is denoted by $H_{2048}(x, y)$.
The discrete $L^2$ error is measured by
\[
\mathrm{err}(K) = \left( \frac{4\pi^2}{K^2} \sum_{i,j=1}^{K} |h_{ij} - H_{2048}(x_i, y_j)|^2 \right)^{\frac12},
\]
where $(x_i, y_j)$ denotes the uniform spatial grid points associated with mesh size $K$.
The resulting errors $\mathrm{err}(K)$ for $K = 16k$ ($k = 1, 2, \dots, 28$) are depicted in Figure~\ref{space_conver},
which clearly demonstrates the expected spectral convergence in space.

\begin{figure}[h!]
	\centering
	\begin{minipage}{0.95\textwidth}
		\centering
		\begin{subfigure}[b]{0.48\textwidth}
			\includegraphics[width=\linewidth]{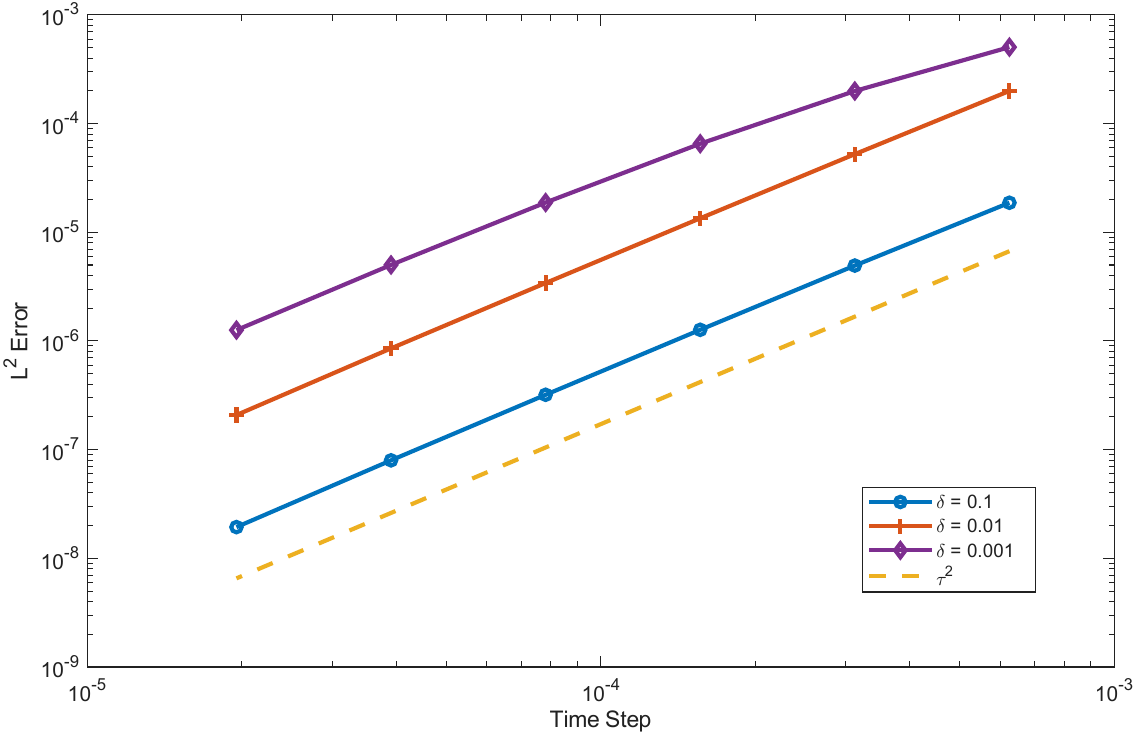}
			\caption{$T=0.05$.}
		\end{subfigure}
		\hfill
		\begin{subfigure}[b]{0.48\textwidth}
			\includegraphics[width=\linewidth]{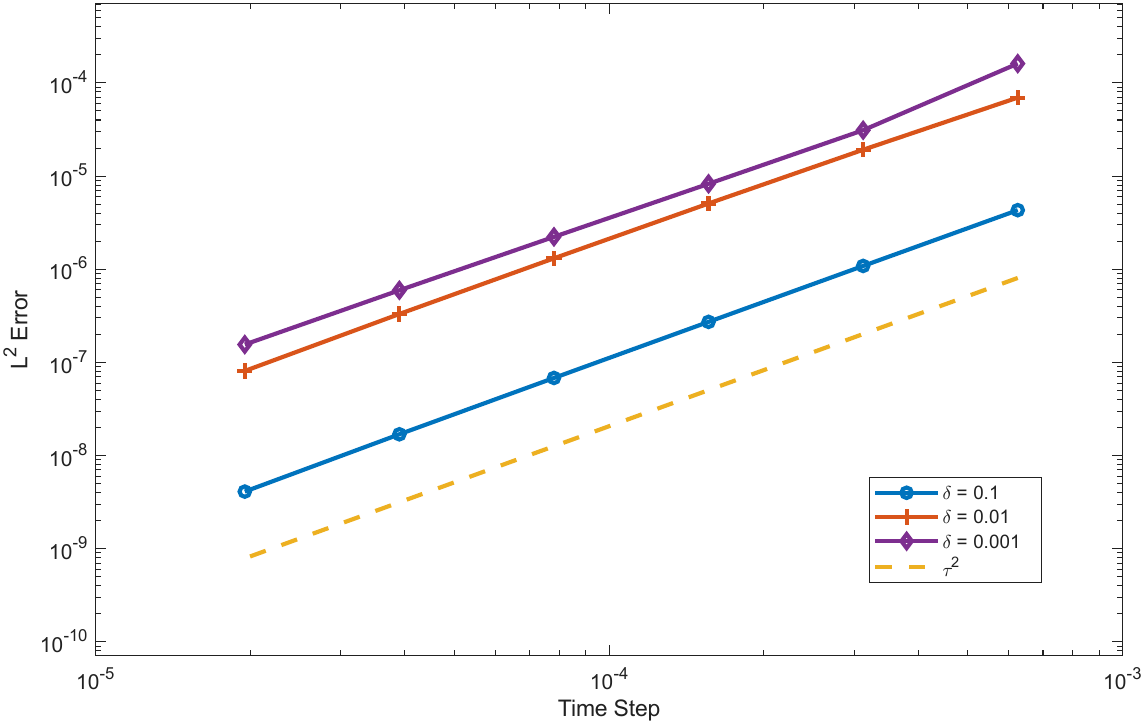}
			\caption{$T=1$.}
		\end{subfigure}
	\end{minipage}
	\caption{Temporal error convergence with varying $\delta$ at $T = 0.05$ and $T = 1$.}
	\label{time convergence test}
\end{figure}

Next, we evaluate the temporal convergence rates of the proposed scheme.
For this purpose, the spatial resolution is fixed at $K = 256$.
Numerical simulations are performed up to $T = 0.05$ and $T = 1$ using a sequence of refined time steps $\tau_k = 2^{-k}\eta$ for $k = 3, 4, \dots, 8$,
where the base step size is chosen as $\eta = 0.005$.
In the absence of an exact analytical solution,
the numerical approximation generated by the sETDRK2 scheme with a fine time step $\tau_{\text{ref}} = 2^{-8}\eta/5$ serves as the reference benchmark.
The discrete $L^2$ errors at $T=0.05$ and $T=1$ for varying $\delta = 0.1, 0.01, 0.001$ are plotted against the time step size $\tau$ in Figure~\ref{time convergence test}.
As anticipated, the error curves clearly exhibit a second-order asymptotic convergence rate.

\subsection{Coarsening dynamics}

The interfacial dynamics governed by \eqref{ss gradient} features a distinctive coarsening mechanism,
where mound-like or pyramidal structures in the surface profile tend to select a uniform, constant slope \cite{johnson1994stable,kohn2003upper,li2003thin}.
To investigate this long-time behavior and the corresponding power-law scaling,
we simulate the two-dimensional model on a large spatial domain $\Omega = (0,100)\times(0,100)$ using a uniform $512\times 512$ mesh.
The interface width parameter is fixed as $\delta = 0.01$, and the time step size is chosen as $\tau = 0.1$.
The simulation is initiated from a stochastic state,
where the initial data $h_0$ is a random perturbation uniformly distributed within $[-0.001, 0.001]$ at each grid point.

\begin{figure}[h!]
	\centering
	\begin{minipage}{\textwidth}
		\centering
		\begin{subfigure}[b]{0.23\textwidth}
			\includegraphics[width=\linewidth]{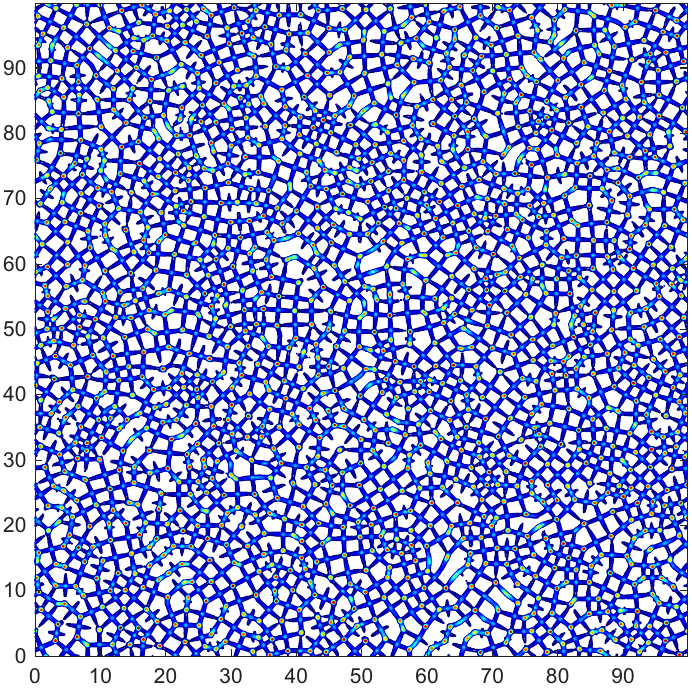}
			\caption*{(a1) $t=1\times 10^2$}
		\end{subfigure}
		\hfill  
		\begin{subfigure}[b]{0.23\textwidth}
			\includegraphics[width=\linewidth]{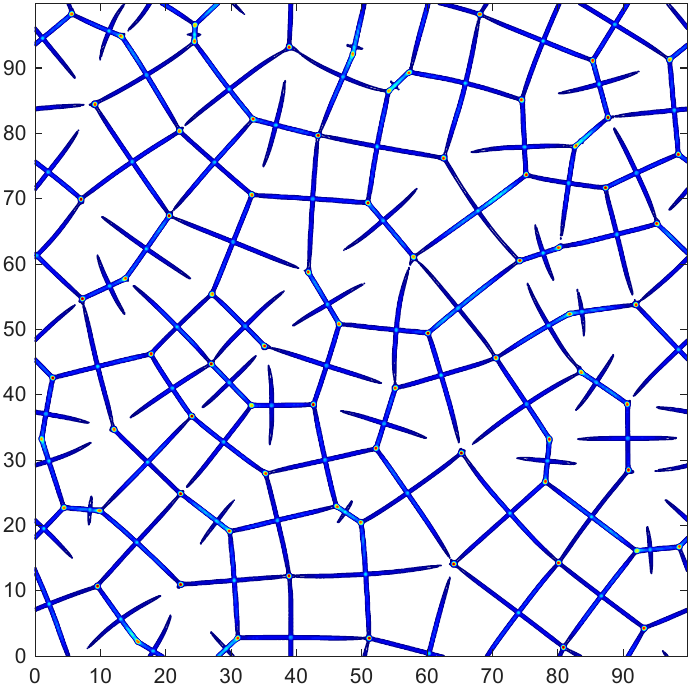}
			\caption*{(b1) $t=1\times 10^4$}
		\end{subfigure}
		\hfill
		\begin{subfigure}[b]{0.23\textwidth}
			\includegraphics[width=\linewidth]{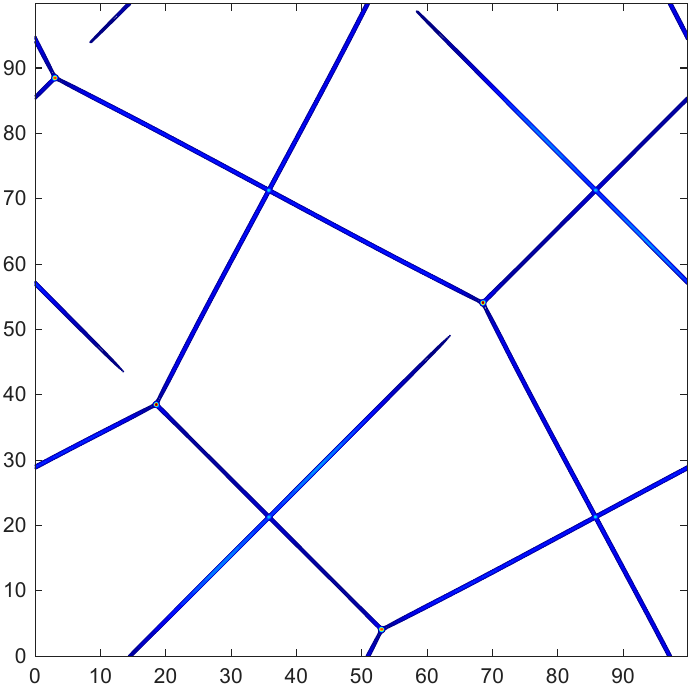}
			\caption*{(c1) $t=5\times 10^5$}
		\end{subfigure}
		\hfill
		\begin{subfigure}[b]{0.23\textwidth}
			\includegraphics[width=\linewidth]{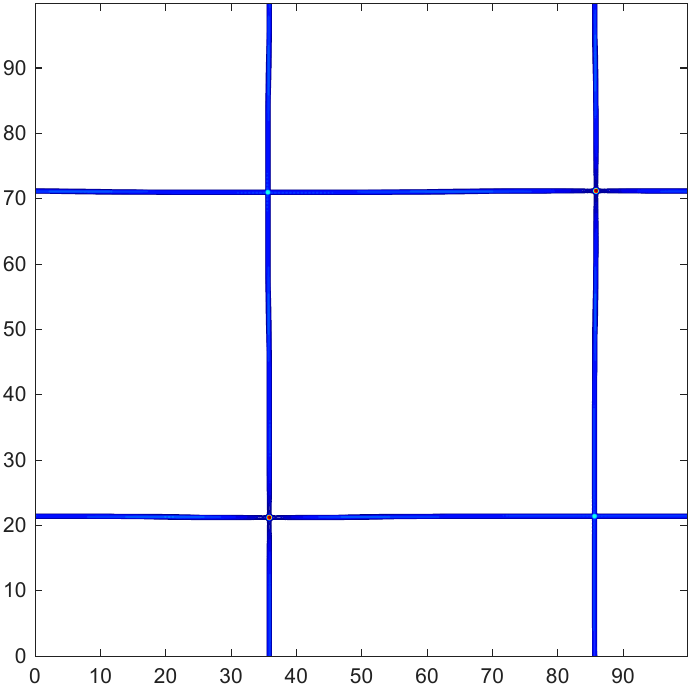}
			\caption*{(d1) $t=1.2\times 10^6$}
		\end{subfigure}
	\end{minipage}
	\\
	\begin{minipage}{\textwidth}
		\centering
		\begin{subfigure}[b]{0.23\textwidth}
			\includegraphics[width=\linewidth]{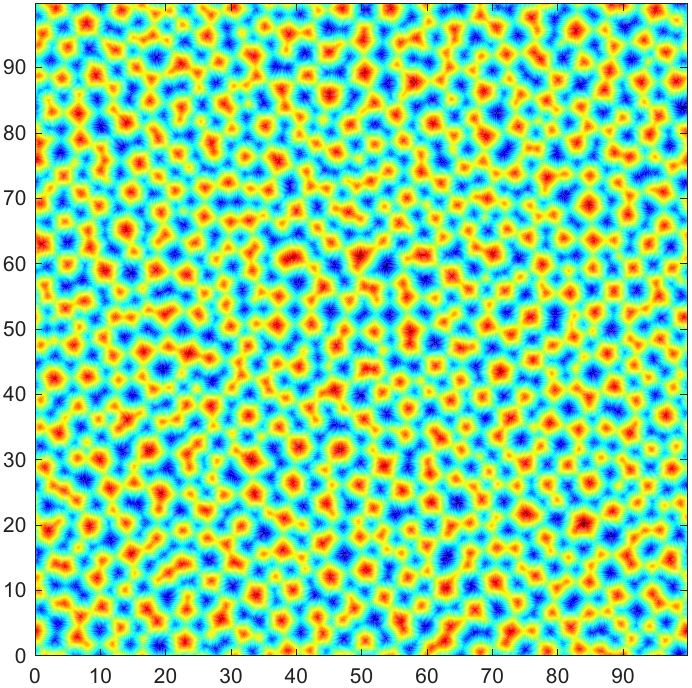}
			\caption*{(a2) $t=1\times 10^2$}
		\end{subfigure}
		\hfill
		\begin{subfigure}[b]{0.23\textwidth}
			\includegraphics[width=\linewidth]{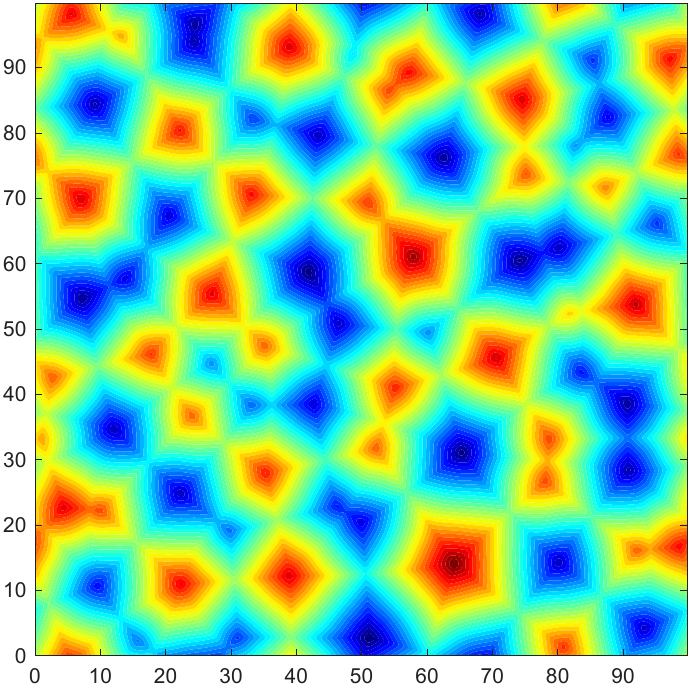}
			\caption*{(b2) $t=1\times 10^4$}
		\end{subfigure}
		\hfill
		\begin{subfigure}[b]{0.23\textwidth}
			\includegraphics[width=\linewidth]{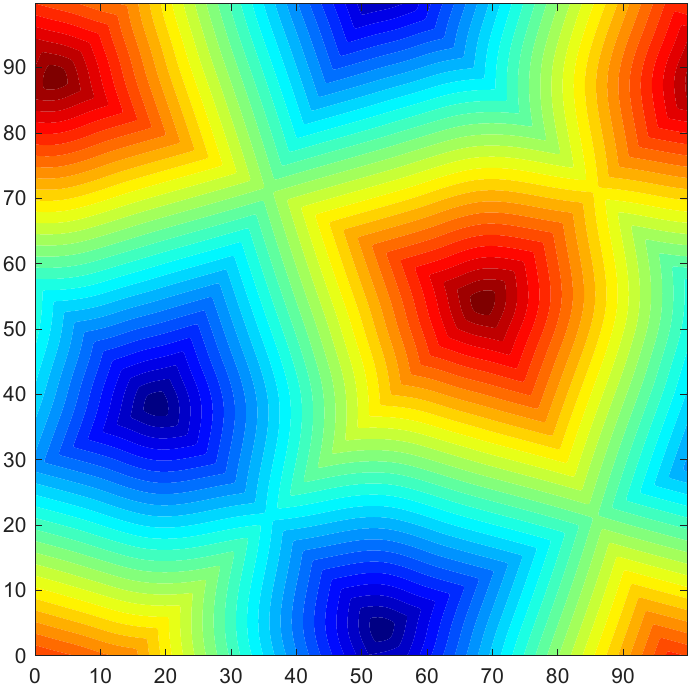}
			\caption*{(c2) $t=5\times 10^5$}
		\end{subfigure}
		\hfill
		\begin{subfigure}[b]{0.23\textwidth}
			\includegraphics[width=\linewidth]{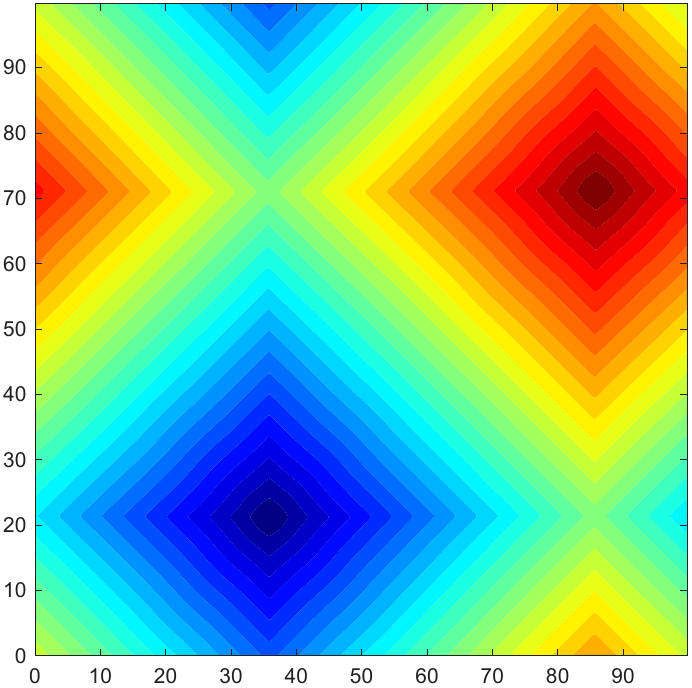}
			\caption*{(d2) $t=1.2\times 10^6$}
		\end{subfigure}
	\end{minipage}
	\caption{Morphological evolution of the free energy $E_{\mathrm{free}}$ (top row) and surface height profile $h$ (bottom row) at various time instants $t = 1\times 10^2, 1\times 10^4, 5\times 10^5, 1.2\times 10^6$ with $\delta = 0.01$.}
	\label{contour}
\end{figure}

Figure~\ref{contour} displays the snapshots of the solution (bottom row)
and the corresponding free energy (top row) at various time instants $t = 1\times 10^2$, $1\times 10^4$, $5\times 10^5$, and $1.2\times 10^6$.
Here, the free energy is defined as
\begin{equation*}
	E_{\mathrm{free}} = \frac{\delta}{2}|\Delta h|^2+\frac{1}{4}(|\nabla h|^2-1)^2.
\end{equation*}
Since the free energy is concentrated on the edges, the contours of $E_{\mathrm{free}}$ effectively delineate the boundaries and facets of the pyramidal structures.

It is seen that as time evolves, the slope selection mechanism becomes increasingly pronounced, accompanied by a significant coarsening of the morphology. Upon approaching a steady state (see $t=1.2\times 10^6$ in Figure~\ref{contour}), the ridges of the pyramids self-organize into a cross-shaped network. This configuration partitions the surface into distinct facets characterized by uniform slopes, thereby forming a highly symmetric profile comprised of a convex mound and a concave valley. The maximum and minimum values of the height profile at this stage are $35.7367$ and $-35.7265$, respectively. These observations illustrate the intrinsic geometric features of the model and confirm the robustness of the slope selection mechanism.

To evaluate the long-time behavior of the system, we monitor four primary physical quantities:
the total energy $E(t)$, the mean height $\bar{h}(t)$, the surface roughness $\omega(t)$, and the characteristic mound width $\lambda(t)$.
Theoretical investigations and extensive literature have established that these quantities
obey the asymptotic power laws $E(t) \sim \mathcal{O}(t^{-1/3})$, $\omega(t)\sim \mathcal{O}(t^{1/3})$, and $\lambda(t) \sim \mathcal{O}(t^{1/3})$
(see, e.g., \cite{brune2014epitaxial,johnson1994stable,moldovan2000interfacial,ortiz1999continuum,rost1997coarsening}).
These scaling laws encode crucial microscopic mechanisms and are experimentally verifiable.

\begin{figure}[h!]
	\centering
	\begin{minipage}{0.95\textwidth}
			\centering
			\begin{subfigure}[b]{0.47\textwidth}
					\includegraphics[width=\linewidth]{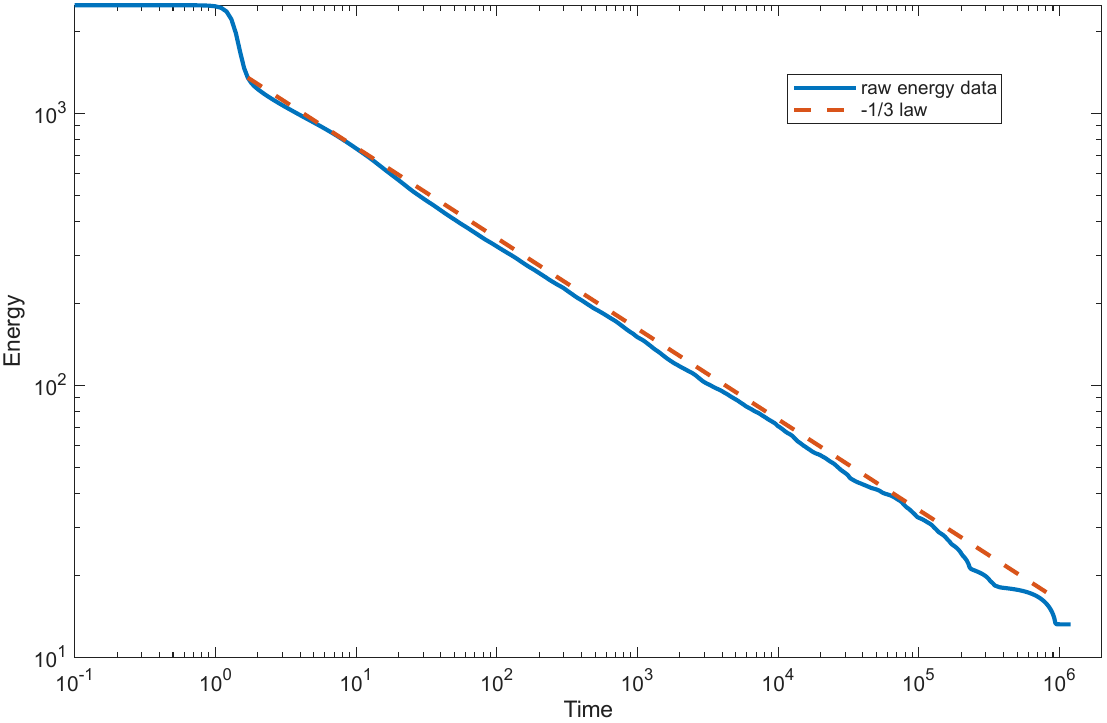}
					\caption{Energy decay law}
					\label{energy_decay_plot}
				\end{subfigure}
			\hfill
			\begin{subfigure}[b]{0.47\textwidth}
					\includegraphics[width=\linewidth]{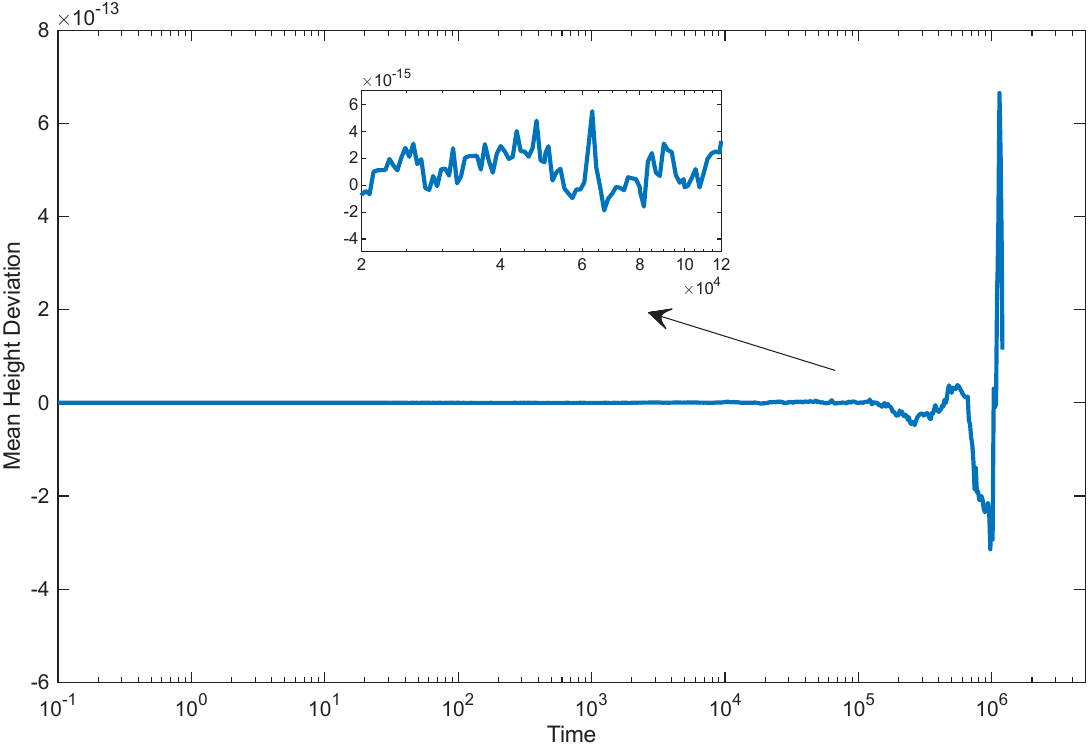}
					\caption{Evolution of mean height deviation}
					\label{mean height evolution}
				\end{subfigure}
		\end{minipage}
	\caption{Temporal evolution of discrete original energy and mean height deviation for the long-time simulation.}
	\label{energy_mean_height}
\end{figure}

The numerical results regarding energy dissipation and mass conservation are presented in Figure~\ref{energy_mean_height}.
As illustrated in Figure~\ref{energy_decay_plot}, the discrete energy \eqref{discrete ener} plotted on a logarithmic scale
aligns asymptotically with the theoretical $\mathcal{O}(t^{-1/3})$ reference line, which confirms the predicted coarsening rate.

To confirm mass conservation, Figure~\ref{mean height evolution} depicts the evolution of the mean height deviation,
defined as $\bar{h}(t)-\bar{h}(0)$ with $\bar{h}(t) = \frac{1}{|\Omega|} \int_{\Omega} h(\mathbf{x}, t)\,\mathrm{d}\mathbf{x}$.
It is observed that throughout the coarsening process, this deviation remains practically zero, which validates the mass-conserving nature of the numerical scheme.
As the system approaches saturation and finite-size effects come into play, slight fluctuations emerge.
This phenomenon indicates that the boundary restrictions begin to influence the dynamics,
resulting in a more intricate behavior of the solution near the saturation regime and further highlighting the necessity of long-time simulations.

\begin{figure}[b!]
	\centering
	\includegraphics[width=0.5\linewidth]{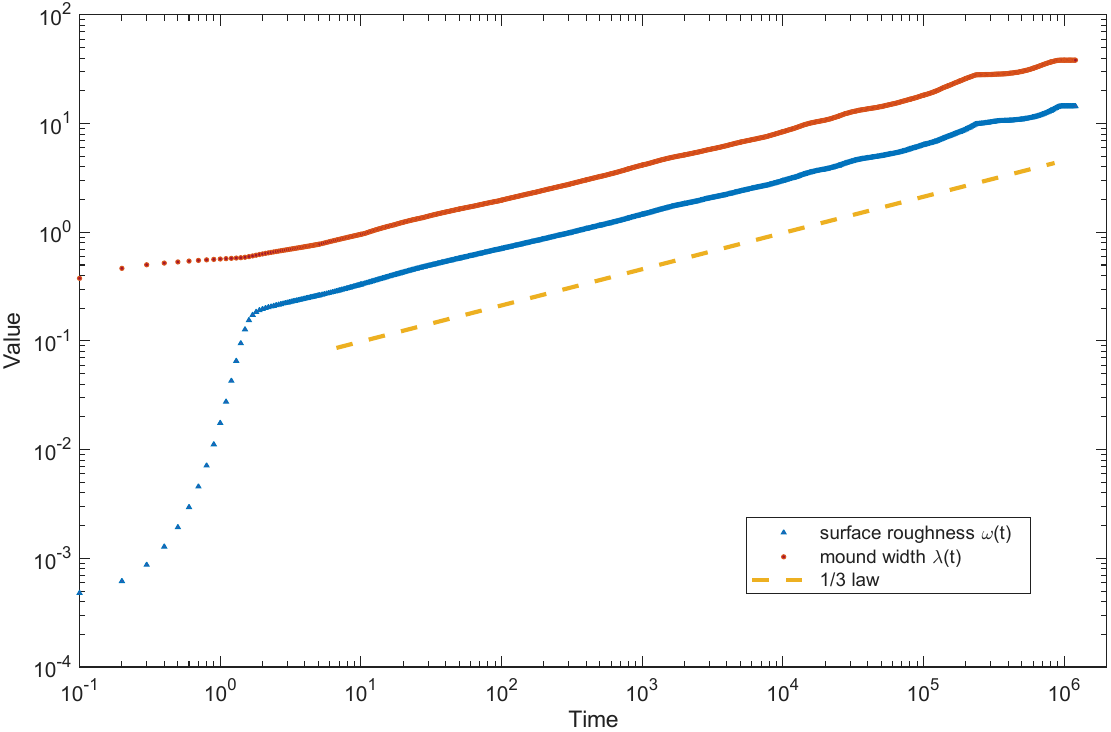}
	\caption{Power-law scaling kinetics of surface roughness $\omega(t)$ and characteristic mound width $\lambda(t)$.
		The solid reference line indicates the theoretical $\mathcal{O}(t^{1/3})$ growth rate.}
	\label{mound_width_roughness_law}
\end{figure}
The surface roughness is quantified by the standard $L^2$ norm of the height profile, namely,
\begin{equation*}
	\omega(t) = \left(\frac{1}{|\Omega|} \int_{\Omega} h^2(\mathbf{x}, t) \, \mathrm{d}\mathbf{x} \right)^{\frac{1}{2}}.
\end{equation*}
Meanwhile, the characteristic mound width $\lambda(t)$, which measures the average spatial scale of the pyramidal cells,
is extracted from the height-height correlation function \cite{moldovan2000interfacial}
\[
K_{hh}(\mathbf{r},t) = \int_{\Omega} h(\mathbf{x} + \mathbf{r},t)h(\mathbf{x},t) \, \mathrm{d}\mathbf{x},
\]
where $\mathbf{r}$ denotes a spatial displacement vector.
For any fixed time $t$, $K_{hh}(\mathbf{r},t)$ operates as a function of $\mathbf{r}$,
displaying an oscillatory profile that reflects the spatial mound structures.
Consequently, the characteristic width $\lambda(t)$ is defined as the first zero crossing point of this correlation function:
\[
\lambda(t) = \inf\{|\mathbf{r}| > 0 : K_{hh}(\mathbf{r},t) = 0\}.
\]

The log-log plots of these two statistical quantities are presented in Figure~\ref{mound_width_roughness_law}.
It is observed that before the onset of finite size saturation, both the surface roughness $\omega(t)$ and the mound width $\lambda(t)$
grow in time according to a power law with an scaling exponent closely approximating $\frac{1}{3}$.
Again, this asymptotic behavior demonstrates an excellent agreement with established theoretical predictions and existing experimental literature,
thereby demonstrating the reliability of the proposed framework.

\section{Concluding remarks}

This paper is devoted to a rigorous global-in-time energy stability analysis for a second-order
stabilized exponential time differencing Runge--Kutta (sETDRK2) scheme for the epitaxial growth model with slope selection.
The main contribution is to overcome the fundamental difficulty of proving original energy dissipation
for high-order linearized schemes applied to gradient flows with non-Lipschitz potentials.
By combining an induction argument, uniform $H^3$ estimates, and a two-dimensional logarithmic interpolation inequality,
we eliminate the need for any artificial assumptions for the $L^\infty$ boundedness
and establish a strict dissipation of the original energy held in the global temporal interval.
The results of this work may also facilitate the development of efficient and energy-stable numerical methods for other large-domain, long-time, and multi-scale simulation problems.

\section*{Acknowledgments}

The research of X. Li is partially supported by Beijing Normal University grant 312200502508.

\appendix
\renewcommand{\thesection}{Appendix \Alph{section}}  
\renewcommand{\theequation}{\Alph{section}.\arabic{equation}}

\section{Proof of Proposition~\ref{G_fun_es_prop}}

For any $f\in\mathcal{M}_N^0$ with the discrete Fourier expansion \eqref{dis_Fourier_expan_of_f},
we can give the Fourier representations of the operators $\mathcal{A}_{1}$ and $\mathcal{A}_{2}$ as
\begin{align*}
	&(\mathcal{A}_{1} f)_{ij} = \sum_{(\ell,m) \in \widehat{J}_N\setminus(0,0)} 
	                              \phi_1(\tau \Lambda_{\ell m})	
	                              \hat{f}_{\ell m} e^{2\pi \mathrm{i} (\ell x_i + m y_j)/L}, \\
	&(\mathcal{A}_{2} f)_{ij} = \sum_{(\ell,m) \in \widehat{J}_N\setminus(0,0)} 
	                              \phi_2(\tau \Lambda_{\ell m})
                                    \hat{f}_{\ell m} e^{2\pi \mathrm{i} (\ell x_i + m y_j)/L},
\end{align*}
where
\begin{equation*}
	\Lambda_{\ell m} = \delta\lambda_{\ell m}^2+\kappa\lambda_{\ell m},\qquad
	\lambda_{\ell m} = \frac{4\pi^2}{L^2}(\ell^2+m^2)
\end{equation*}
denote the eigenvalues of $L_\kappa$ and $(-\Delta_{N})$ associated with the Fourier mode $(\ell,m)$, respectively.

The inequalities in \eqref{gn12_es} follow directly from the estimates established in Lemma~\ref{phi_es}.
The identity \eqref{gn6_es} is readily obtained by applying Parseval's identity alongside the summation-by-parts formula,
and the details are omitted for brevity.
The weighted Sobolev's inequality \eqref{weig sob} comes from repeated applications of Cauchy's inequality:
	\begin{equation*}
		\begin{aligned}
		 	\|\nabla_{N} f\|_2 = |\langle f, \Delta_{N} f \rangle|^{\frac{1}{2}}
		&\le \| f\|_2^{\frac{1}{2}} \cdot \|\Delta_{N} f\|_2^{\frac{1}{2}}, \\
			\| \Delta_{N} f\|_2 = |\langle \nabla_{N} f, \nabla_{N}\Delta_{N} f \rangle|^{\frac{1}{2}} 
		&\le \|\nabla_{N} f\|_2^{\frac{1}{2}} \cdot \|\nabla_{N}\Delta_{N} f\|_2^{\frac{1}{2}}.
		\end{aligned}
	\end{equation*}
With a backward substitution, we have
	\begin{equation*}
		\|\nabla_{N} f\|_2 \le \| f\|_2^{\frac{1}{2}} \cdot \|\nabla_{N} f\|_2^{\frac{1}{4}} \cdot \|\nabla_{N}\Delta_{N} f\|_2^{\frac{1}{4}},
	\end{equation*}
which leads to \eqref{weig sob}.

\section{Proof of Proposition~\ref{extra_es_G}}

By Parseval's identity, we observe that
\begin{align*}
	   \|\mathcal{A}_{1}^{-\frac12} f\|_2^2 
	&= L^2 \sum_{(\ell,m) \in \widehat{J}_N\setminus(0,0)} \frac{\tau\Lambda_{\ell m}}{1 - e^{-\tau \Lambda_{\ell m}}} |\hat{f}_{\ell m}|^2,\qquad
	   \|\Delta_{N} f\|_2^2 
	= L^2 \sum_{(\ell,m) \in \widehat{J}_N\setminus(0,0)} \lambda_{\ell m}^2 |\hat{f}_{\ell m}|^2.
\end{align*}
By comparing the Fourier coefficients, it suffices to show that
there exists a positive constant $C_{\Omega}$, depending solely on $\Omega$, such that
\begin{equation*}
	\frac{1-e^{-\tau\Lambda_{\ell m}}}{\tau\Lambda_{\ell m}}\lambda_{\ell m}^2 \ge C_{\Omega} > 0, \quad \text{for all } (\ell,m) \in \widehat{J}_N\setminus(0,0).
\end{equation*}
Utilizing the elementary inequality $\frac{1-e^{-x}}{x} \ge \frac{1}{1+x}$ for $x > 0$,
and incorporating the time step size constraints $\tau\delta \le 1$ and $\tau\kappa \le 1$,
we arrive at the following lower bound
\begin{equation*}
\frac{1-e^{-\tau\Lambda_{\ell m}}}{\tau\Lambda_{\ell m}}\lambda_{\ell m}^2
\ge \frac{\lambda_{\ell m}^2}{1 + \tau(\delta\lambda_{\ell m}^2+\kappa\lambda_{\ell m})}
\ge \frac{\lambda_{\ell m}^2}{1 + \lambda_{\ell m}^2 + \lambda_{\ell m}}.
\end{equation*}
Note that the function $\frac{y^2}{1 + y^2 + y}$ is strictly increasing for $y > 0$,
and the minimum of $\lambda_{\ell m}$ among all nonzero modes is $\lambda_{10} = \lambda_{01} = \frac{4\pi^2}{L^2}$.
We then conclude that
\[
\frac{1-e^{-\tau\Lambda_{\ell m}}}{\tau\Lambda_{\ell m}}\lambda_{\ell m}^2
\ge \frac{\lambda_{10}^2}{1 + \lambda_{10}^2 + \lambda_{10}} =: C_\Omega,
\]
which completes the proof.

\bibliographystyle{amsplain}
\bibliography{references}

\end{document}